\documentclass[pdflatex,sn-mathphys-num]{sn-jnl}

\usepackage{graphicx}
\usepackage{multirow}
\usepackage{amsmath,amssymb,amsfonts,mathtools}
\usepackage{amsthm}
\usepackage{mathrsfs}
\usepackage[title]{appendix}
\usepackage{xcolor}
\usepackage{textcomp}
\usepackage{manyfoot}
\usepackage{booktabs}
\usepackage{longtable}
\usepackage{tabularx}
\usepackage{array}
\usepackage{enumitem}
\usepackage{algorithm}
\usepackage{algorithmicx}
\usepackage{algpseudocode}
\usepackage{listings}
\usepackage{placeins}

\usepackage[T1]{fontenc}
\usepackage{lmodern}
\usepackage{microtype}
\usepackage{setspace}

\def\bfi#1{{\bf{#1}}}

\definecolor{codebg}{RGB}{247,247,247}
\definecolor{codeframe}{RGB}{210,210,210}
\definecolor{commentgreen}{RGB}{0,110,45}
\definecolor{keywordblue}{RGB}{0,65,145}
\definecolor{stringred}{RGB}{150,30,30}

\lstdefinestyle{matlabstyle}{
	language=Matlab,
	basicstyle=\ttfamily\small,
	backgroundcolor=\color{codebg},
	frame=single,
	rulecolor=\color{codeframe},
	keywordstyle=\color{keywordblue}\bfseries,
	commentstyle=\color{commentgreen},
	stringstyle=\color{stringred},
	breaklines=true,
	columns=fullflexible,
	keepspaces=true,
	showstringspaces=false
}

\lstdefinestyle{cppstyle}{
	language=C++,
	basicstyle=\ttfamily\small,
	backgroundcolor=\color{codebg},
	frame=single,
	rulecolor=\color{codeframe},
	keywordstyle=\color{keywordblue}\bfseries,
	commentstyle=\color{commentgreen},
	stringstyle=\color{stringred},
	breaklines=true,
	columns=fullflexible,
	keepspaces=true,
	showstringspaces=false
}

\lstdefinelanguage{GAMS}{
	morekeywords={
		Variables,Variable,Positive,Negative,Free,Binary,Integer,
		Equations,Equation,Model,Solve,using,MCP,
		sqr,sqrt,exp,log,log10,sin,cos,tan,asin,acos,atan,
		sinh,cosh,tanh,abs,min,max,sign,mod,power,rpower,vcpower,cvpower
	},
	sensitive=false,
	morestring=[b]'
}

\lstdefinestyle{gamsstyle}{
	language=GAMS,
	basicstyle=\ttfamily\small,
	backgroundcolor=\color{codebg},
	frame=single,
	rulecolor=\color{codeframe},
	keywordstyle=\color{keywordblue}\bfseries,
	commentstyle=\color{commentgreen},
	stringstyle=\color{stringred},
	breaklines=true,
	columns=fullflexible,
	keepspaces=true,
	showstringspaces=false
}

\setlist[itemize]{leftmargin=2em}
\setlist[enumerate]{leftmargin=2.2em}
\DeclareRobustCommand{\code}[1]{\texttt{#1}}

\newcommand{\R}{\mathbb{R}}
\newcommand{\Inf}{\infty}

\theoremstyle{thmstyleone}

\theoremstyle{thmstyletwo}

\theoremstyle{thmstylethree}

\begin{document}
	
	\title[Portable MCP evaluation framework]{GMS Portable: A Multi-language Environment for Mixed Complementarity Problems}
	\author[1]{\fnm{Morteza} \sur{Kimiaei}}
	\email{morteza.kimiaei@univie.ac.at}
	
	\author{\fnm{Vyacheslav} \sur{Kungurtsev}}
	\email{slavakung5@gmail.com}
	
	\author[3]{\fnm{Claudia} \sur{Sagastiz\'abal}}
	\email{sagastiz@unicamp.br}
	
	\author[4]{\fnm{Mikhail} \sur{Solodov}}
	\email{solodov@impa.br}
	
	\affil[1]{%
		\orgdiv{Department of Mathematics, Faculty of Mathematics},
		\orgname{University of Vienna},
		\orgaddress{\street{Oskar-Morgenstern-Platz 1}, \city{Vienna}, \postcode{1090}, \country{Austria}}}
	
	\affil[3]{%
		\orgname{Universidade Estadual de Campinas},
		\orgaddress{\street{Rua S\'ergio Buarque de Holanda 651}, \city{Campinas}, \postcode{13083-859}, \state{SP}, \country{Brazil}}}
	\affil[4]{%
		\orgname{IMPA -- Instituto de Matem\'atica Pura e Aplicada},
		\orgaddress{\street{Estrada Dona Castorina 110}, \city{Rio de Janeiro}, \postcode{22460-320}, \state{RJ}, \country{Brazil}}}
	
\abstract{We present a reusable \texttt{C++17} framework for constructing and evaluating mixed complementarity problem (MCP) benchmarks from scalarized \texttt{GAMS} model files, without requiring a commercial \texttt{GAMS} license at evaluation time or supporting general indexed model generation. A shared parser and reverse-mode differentiation core is exposed through \texttt{MATLAB} and a portable shared library providing native compressed sparse row Jacobians and interfaces for \texttt{Python}, \texttt{Julia}, and \texttt{GNU Octave}. Of 598 examined source files, 597 yielded supported scalarized MCP instances, and 333 admitted a same-dimension nonlinear complementarity problem (NCP) reformulation. Excluding five large instances with at least 10,000 variables per our resource policy, 589 of the remaining 592 MCPs evaluate finitely at their supplied starting points, while the other three become finite after a small interior perturbation. For the 333 eligible NCPs, 332 evaluate finitely at bound-projected starts and all 333 at interior diagnostic points, with automated \texttt{Python} workflows generating full tabular and document reports. Against 528 independent \texttt{GAMS} references, all 528 mapping evaluations and 527 classical Jacobians satisfied the declared scaled tolerances, with one nonfinite Jacobian case reported separately. Native sparse library, \texttt{MATLAB}/\texttt{Octave}
bridge, \texttt{Python}, and \texttt{Julia} tests passed in the reported \texttt{Linux} environment, though solver performance and comprehensive cross-language parity remain outside this evaluation-focused scope.}

	\keywords{nonlinear complementarity problems, mixed complementarity problems, scalarized \texttt{GAMS}, \texttt{C++} evaluation core, \texttt{MATLAB} \texttt{MEX}, \texttt{GNU Octave}, \texttt{Python}, \texttt{Julia}, sparse \texttt{CSR} Jacobians, automatic differentiation, mixed complementarity benchmarks}
	

	\maketitle

\begin{sloppypar}
\section{Introduction}
	\label{sec:introduction}
	
	Mixed complementarity problems (MCPs)
\cite{cottle_pang_stone,facchinei_pang,facchinei_pang_vol2,ferris_pang_applications,
izmsol:Springer}, stated formally in Section~\ref{sec:scope} below,
are a special case of variational inequalities, which provide a common mathematical formulation for various equilibrium systems, including first-order optimality conditions in constrained optimization, but crucially going beyond standard optimization. MCPs involve a (non)linear mapping and a generalized box (componentwise lower and upper bounds, some of which can be infinite/absent). Specifically, the mapping components vanish in the interior of the corresponding intervals defining the box, and satisfy the appropriate sign conditions at active bounds. This includes (non)linear complementarity problems corresponding to the generalized box being the nonnegative orthant, Karush--Kuhn--Tucker optimality conditions in optimization, and variational equilibria in generalized Nash games, to name some relevant
contexts. Applications in economic equilibrium, engineering networks, and strategic interactions illustrate its scope \cite{ferris_pang_applications,ferris_munson_gams_path}.
	
	Algorithmic approaches include, projection-type methods
(some examples are \cite{fr:94,soltse:proj,solodov_svaiter_projection,malitsky}; 
see also \cite{facchinei_pang_vol2}) and (nonsmooth) Newton-type 
	methods with appropriate globalization mechanisms (some examples are
	\cite{ralph,dirkse_ferris_path,billups_dirkse_ferris,fkm:99,lfk:00,dis:mcp}; see also \cite{facchinei_pang_vol2,izmsol:Springer}).
	Their numerical assessment requires reproducible access to problem
	instances, including the mapping and its defining expressions, equation--variable matching, starting values, bounds, and derivative
information. This paper concerns the construction and evaluation of such benchmark instances.
	The \texttt{MCPLIB} collection of Dirkse and Ferris
	\cite{dirkse_ferris_mcplib} established a common basis for testing
	complementarity algorithms using application-based models and function
	and Jacobian evaluations through \texttt{GAMS} \cite{gams_modelsolve}. Ferris and Munson
	\cite{ferris_munson_gams_path} described complementarity modeling in
	\texttt{GAMS} and its connection with the \texttt{PATH} solver
\cite{dirkse_ferris_path}.
	These works provide the modeling and benchmark foundations on which
	our implementation builds.

	Reusable evaluation interfaces also have important predecessors. 
Interfaces for \texttt{C} and \texttt{MATLAB} 
that read \texttt{GAMS}-generated scratch data without requiring a local \texttt{GAMS} installation at runtime were developed 
in \cite{dirkse_ferris_gams_matlab_1999}. Our framework parses scalarized \texttt{GAMS} source text directly. 
Canonical complementarity representations in \texttt{AMPL} with \texttt{MATLAB} \texttt{MEX} callbacks were introduced in \cite{ferris_fourer_gay_1999}, and the \texttt{AMPL Solver Library} (\texttt{ASL}) \cite{ampl_mp_components} provides automatic differentiation for exported \texttt{.nl} models (which \texttt{GAMS} \texttt{CONVERT} \cite{gams_convert} can generate upstream). Rather than relying on \texttt{ASL} or pre-generated scratch binaries, our dedicated 
restricted-source parser and evaluator reuses scalarized \texttt{GAMS} MCP collections across multiple host languages from a single codebase (Table~\ref{tab:interface-comparison}).

\begin{table}[htbp]
	\centering
	\caption{Comparison with representative existing model-access routes.}
	\label{tab:interface-comparison}
	\small
	\setlength{\tabcolsep}{5pt}
	\begin{tabularx}{\linewidth}{
			>{\raggedright\arraybackslash}p{0.21\linewidth}
			>{\raggedright\arraybackslash}p{0.19\linewidth}
			>{\centering\arraybackslash}p{0.13\linewidth}
			>{\raggedright\arraybackslash}X}
		\toprule
		Route & Input representation & \texttt{GAMS} needed? & Main distinction\\
		\midrule
		Original \texttt{GAMS}/\texttt{MATLAB} interface \cite{dirkse_ferris_gams_matlab_1999} & \texttt{GAMS}-generated data & No & Reusable MCP function and derivative access from previously generated data.\\
		\addlinespace[4pt]
		\texttt{AMPL}/\texttt{ASL} \cite{ferris_fourer_gay_1999,ampl_mp_components} & Generated \texttt{.nl} & No & Established model-access and automatic-differentiation infrastructure.\\
		\addlinespace[4pt]
		\texttt{GAMS} export/API \cite{gams_convert,gams_api_main} & Generated/exported model & Route dependent & Provides generation, export, or direct access to a \texttt{GAMS} model instance.\\
		\addlinespace[4pt]
		Present framework & Scalarized \texttt{GAMS} source & No & Direct restricted-source parsing, explicit MCP matching, sparse derivatives, and multi-host benchmark access.\\
		\bottomrule
	\end{tabularx}
\end{table}

	Supported input files contain scalar variables, equations, numerical attributes, and explicit or auto-matched MCP model/solve statements, excluding indexed sets, symbolic sums, general parameter transformations, and model-affecting compiler directives. Separating standalone evaluation from general \texttt{GAMS} model generation cleanly decouples MCP record construction from host-language data adaptation.
	
	Our \texttt{C++17} core constructs expression graphs, resolves MCP equation--variable matching, substitutes fixed full-space variables, and computes sparse reverse-mode derivatives \cite{griewank_walther} (returning classical Jacobians on smooth computations and documented graph-based values at primitive nonsmooth points). Two host routes expose this core: the \texttt{MATLAB} \texttt{MEX} interface returns $(x_0, l, u)$ and a \texttt{MATLAB}-owned structure $P$, reconstructing expression graphs per callback and assembling compressed sparse column (\texttt{CSC}) derivatives for the \texttt{TE} benchmark database. The portable shared library maintains a persistent native problem object and exposes compressed sparse row (\texttt{CSR}) Jacobians to \texttt{MATLAB}/\texttt{Octave}, \texttt{Python}, and \texttt{Julia} adapters (Section~\ref{subsec:portable-library}). If MCP variables all have one-sided bounds, an affine variable transformation yields an equivalent same-dimension NCP evaluated directly via wrappers around the MCP callbacks.

Summing up, our contribution lies in the integrated, reproducible workflow 
of established techniques
(expression graphs, reverse accumulation, and affine variable shifts)
for scalarized \texttt{GAMS} MCP benchmarks. This is done by providing
\begin{enumerate}
		\item a standalone \texttt{C++17} parser and evaluator supporting explicit and automatic MCP matching and fixed-variable restoration;
		\item sparse reverse-mode differentiation via \texttt{MATLAB} \texttt{MEX} (\texttt{CSC}) and native shared-library (\texttt{CSR}) interfaces;
		\item host bindings for \texttt{MATLAB}/\texttt{Octave}, \texttt{Python}, and \texttt{Julia}, including same-dimension MCP-to-NCP wrappers; and
		\item audits across 597 supported MCPs and 333 eligible NCPs, validated against 528 independent \texttt{GAMS} references and finite-difference checks (exhaustive source-model semantics and full cross-language parity remain open).
	\end{enumerate}

The work is organized as follows. Section~\ref{sec:scope} formalizes the MCP setting and scalarized input scope. Section~\ref{sec:parsing-matching} details scalar \texttt{GAMS} parsing, expression compilation, and equation--variable matching. Section~\ref{sec:architecture-evaluation} describes the software architecture, \texttt{MATLAB} serialization, mapping evaluation, reverse-mode differentiation, and safeguards. Section~\ref{sec:ncp} develops the same-dimension MCP-to-NCP affine reformulation. Section~\ref{sec:validation} consolidates the computational validation evidence, derivative checks, and portable sparse-Jacobian benchmark diagnostics. Section~\ref{sec:interfaces-usage} documents the host interfaces, reproducibility requirements, and distributed package workflows. 
The utility of the environment is
illustrated in Subsection~\ref{subsec:nlsolve-example}
by integrating our evaluation
framework within the \texttt{Julia} package
\texttt{NLsolve.jl}, to easily solve  
instances in \texttt{MCPLIB}.
Section~\ref{sec:conclusions} concludes with scope limitations and future directions. Worked examples and procedures appear in the appendices.

\section{Mathematical setting and supported scope}
	\label{sec:scope}
	
This section presents the mathematical
formulation of MCPs and describes the class of
scalarized \texttt{GAMS} models supported by our
framework.
	
	\subsection{Mixed complementarity formulation}
	\label{subsec:mcp-formulation}
	
	Let $\mathcal{D}\subseteq\mathbb{R}^n$, $F:\mathcal{D}\to\mathbb{R}^n$, and
	\[
	l\in(\mathbb{R}\cup\{-\infty\})^n,\qquad
	u\in(\mathbb{R}\cup\{+\infty\})^n,\qquad
	l_i<u_i,\quad i=1,\ldots,n,
	\]
	where $\mathcal{D}$ captures domain restrictions such as logarithms or division. Defining the generalized box $C=[l,u]:=\{x\in\mathbb{R}^n:l_i\leq x_i\leq u_i,\ i=1,\ldots,n\}$, the MCP seeks $x\in C\cap\mathcal{D}$ such that, for each $i=1,\ldots,n$,
	\begin{equation}\label{eq:mcp-componentwise}
		\begin{cases}
			F_i(x)=0, & l_i<x_i<u_i,\\
			F_i(x)\geq0, & x_i=l_i\quad (l_i>-\infty),\\
			F_i(x)\leq0, & x_i=u_i\quad (u_i<+\infty).
		\end{cases}
	\end{equation}
	This covers free variables ($l_i=-\infty$, $u_i=+\infty$), one-sided bounds, and finite two-sided bounds. Fixed variables are omitted and substituted at their common lower and upper bounds regardless of stale initial levels; for explicitly matched fixed pairs, the paired row is also removed \cite{gams_modelsolve} (Section~\ref{sec:parsing-matching}).
	
	When $C=\mathbb{R}_+^n$, \eqref{eq:mcp-componentwise} reduces to the nonlinear complementarity problem (NCP):
\begin{equation}\label{ncp}
x_i\geq0,\qquad F_i(x)\geq0,\qquad x_iF_i(x)=0, \qquad i=1,\ldots,n.
\end{equation}
Using the normal cone $N_C(x)=\{v\in\mathbb{R}^n:\langle v,z-x\rangle\leq0\ \forall z\in C\}$ for $x\in C$ (and $\varnothing$ otherwise), the MCP is equivalently $0\in F(x)+N_{[l,u]}(x)$, $x\in\mathcal{D}$.
\paragraph{From scalar \texttt{GAMS}
equations to the MCP mapping} For a scalar equation ``\lstinline[style=gamsstyle]|e_i.. a_i(x) =G= b_i(x)|'' (or \code{=E=}, \code{=L=}, \code{=N=}), after substituting fixed variables and reducing the system, the MCP mapping component is
\begin{equation}\label{eq:gams-mapping-component}
F_i(x):=a_i(x)-b_i(x)=\operatorname{LHS}_i(x)-\operatorname{RHS}_i(x).
\end{equation}
Rows are ordered to match the paired MCP variable $x_i$. The relation marker is stored as metadata for matching and sense/bound checks without altering \eqref{eq:gams-mapping-component} (e.g., \code{=L=} rows are not negated). Complementarity conditions are governed by the paired variable bounds under admissible row-sense/bound rules \cite{gams_modelsolve,ferris_munson_gams_path}: $x_i\ge 0 \perp F_i(x)\ge 0$ when $l_i=0, u_i=+\infty$; $F_i(x)=0$ when $x_i$ is free; and $F_i(x)\le 0$ at a finite upper bound.
\subsection{Supported scalarized \texttt{GAMS} input}
Supported inputs comprise scalar variable and equation declarations, scalar equation definitions, numeric scalar attribute assignments, and a unique MCP model/solve specification (detailed in Section~\ref{sec:parsing-matching}). General \texttt{GAMS} compilation and generation semantics lie outside this scope. Specifically, the standalone layer does not implement:
\begin{itemize}
\item sets, aliases, domains, or indexed symbols (\code{Sets i /1*10/; Variables x(i);});
\item parameters, tables, or data transformations;
\item \code{sum}, \code{prod}, dollar conditions, \code{ord}, or \code{card};
\item conditional compilation, include-file expansion, model-affecting compiler directives;
\item arbitrary execution logic; 
\item integrality constraints for integer or binary variables (any bound-only handling is strictly a continuous relaxation).
\end{itemize}
Unsupported model-affecting directives must be rejected before preprocessing rather than stripped while keeping enclosed statements. Although tools like \texttt{GAMS} \texttt{CONVERT} \cite{gams_convert} can generate scalarized files upstream, standalone evaluation relies solely on our documented syntax, domain, and matching rules.

\section{Scalar \texttt{GAMS} parsing, compilation, and MCP matching}
	\label{sec:parsing-matching}
	
	This section details how scalarized \texttt{GAMS} source text is lexed, compiled into forward-ordered expression graphs, and reduced into a square MCP system.
	
	\subsection{Scalar \texttt{GAMS} parsing and expression compilation}
	
	The parser reads input files as binary text and enforces a size limit of $512$~MiB before string allocation.
	
	Whole-line comments (``\lstinline[style=gamsstyle]|*|'' in column~1 before whitespace trimming) and ``\lstinline[style=gamsstyle]|$ontext ... $offtext|'' blocks are stripped, while indented continuation stars (e.g., ``\lstinline[style=gamsstyle]|*(power(x1 + x2,2) + x3)|'') are preserved as multiplication. Model-affecting directives (such as \code{\$ifthen} or \code{\$include}) outside comments or quotes are rejected before any text is discarded; only explicitly allowlisted presentation directives may be ignored.
	
	A character-by-character scanner splits statements at semicolons outside single- and double-quoted strings, handling doubled-quote escapes.
	
	The parser accepts scalar \code{Variables}, \code{Free Variables}, \code{Positive Variables}, \code{Negative Variables}, \code{Binary Variables}, and \code{Integer Variables} with the default bounds in Table~\ref{tab:gams-default-bounds} \cite{gams_variables}. Discrete variables are treated as continuous ones.
	
	\begin{table}[htbp]
		\centering
		\caption{Default variable bounds in \texttt{GAMS}.}
		\label{tab:gams-default-bounds}
		\begin{tabular}{lll}
			\toprule
			Declaration & Lower bound & Upper bound\\
			\midrule
			ordinary/free & \(-\Inf\) & \(+\Inf\)\\
			positive & \(0\) & \(+\Inf\)\\
			negative & \(-\Inf\) & \(0\)\\
			binary & \(0\) & \(1\)\\
			integer & \(0\) & \(+\Inf\)\\
			\bottomrule
		\end{tabular}
	\end{table}
	
	Scalar assignments \code{xj.l = a}, \code{xj.lo = a}, \code{xj.up = a}, and \code{xj.fx = a} (which sets $l_j=u_j=x_{0,j}=a$) require numeric right-hand sides and are applied in source order prior to the selected MCP solve; post-solve instance modifications are rejected. Because setting equal bounds via \code{.lo} and \code{.up} does not automatically overwrite \code{.l} \cite{gams_variables}, every fixed variable ($l_j=u_j=\bar{z}_j\in\R$) is normalized to substitute $\bar{z}_j$ during evaluation. 
	
	\paragraph{\textbf{Treatment of \code{eps}}}
    
	The token \code{eps} maps to \code{0.0} in attributes and expressions, preserving arithmetic zero but not \texttt{GAMS} extended-range sparse-record semantics.
	Scalar definitions ``\lstinline[style=gamsstyle]|e17.. <LHS> =E= <RHS>|'' (and \code{=G=}, \code{=L=}, \code{=N=}) locate the unique top-level relation marker, compile $(\operatorname{LHS})-(\operatorname{RHS})$ into a single expression graph, and retain the relation sense as metadata.
	
	The lexer recognizes floating-point literals, case-insensitive scalar identifiers, parentheses, commas, and operators \code{+}, \code{-}, \code{*}, \code{/}, \code{**}, and \code{\textasciicircum} (an evaluator alias for exponentiation). Precedence follows \texttt{GAMS} rules \cite{gams_parameters,gams_condexpr}: parentheses/functions outrank exponentiation, which outranks multiplication/division, which outranks addition/subtraction and unary signs, with left-to-right associativity at equal levels (so \code{2**2**3} $= (2^2)^3 = 64$ and \code{-2**2} $= -(2^2) = -4$). Expressions must consume all tokens.
	
	Table~\ref{tab:supported-functions} lists supported functions alongside constants \code{pi}, \code{inf}/\code{infinity}, and \code{eps}.
	
\begin{table}[htbp]
	\centering
	\caption{Supported functions and their numerical interpretations.}
	\label{tab:supported-functions}
	\small
	\setlength{\tabcolsep}{5pt}
	\begin{tabularx}{\linewidth}{
			>{\raggedright\arraybackslash}p{0.34\linewidth}
			>{\raggedright\arraybackslash}X}
		\toprule
		Function form & Numerical interpretation or required restriction \\
		\midrule
		\code{sqr(a)}, \code{sqrt(a)} & $a^2$ and real square root. \\
		\code{exp(a)}, \code{log(a)}, \code{log10(a)} & Exponential, natural logarithm, and base-10 logarithm. \\
		\code{sin(a)}, \code{cos(a)}, \code{tan(a)} & Trigonometric functions. \\
		\code{asin}/\code{arcsin}, \code{acos}/\code{arccos}, \code{atan}/\code{arctan} & Unary inverse trigonometric functions. \\
		\code{sinh(a)}, \code{cosh(a)}, \code{tanh(a)} & Hyperbolic functions. \\
		\code{abs(a)}, \code{sign(a)} & Absolute value and sign (see reverse rules in Section~\ref{subsec:reverse-mode}). \\
		\code{erf(a)} & Gaussian error function $\mathrm{erf}(a)$. \\
		\code{errorf(a)} & Standard normal CDF $\Phi(a)$ (distinct from \code{erf(a)}). \\
		\code{floor(a)}, \code{ceil(a)}, \code{round(a)}, \code{trunc(a)} & Unary rounding operations. \\
		\code{power(a,N)} & Integer power with constant integer exponent $N$. \\
		\code{rpower(a,b)} & \texttt{GAMS} real power (excludes negative bases). \\
		\code{vcpower(a,B)} & Power with nonnegative base and constant exponent $B$. \\
		\code{cvpower(A,b)} & Power with constant nonnegative base $A$. \\
		\code{mod(a,b)} & Remainder via \code{std::fmod} ($b \neq 0$). \\
		\code{min(...)}, \code{max(...)} & Two or more arguments lowered as a binary chain. \\
		\bottomrule
	\end{tabularx}
\end{table}
	
	\paragraph{\bfi{Normal CDF and error function}}
    
	\texttt{GAMS} \code{errorf} denotes the standard normal CDF $\Phi(a)=\frac{1}{2}(1+\operatorname{erf}(a/\sqrt{2}))$ with $\Phi(0)=1/2$ and $\Phi'(0)=1/\sqrt{2\pi}$ \cite{gams_errorf_test}, whereas $\operatorname{erf}(0)=0$ and $\operatorname{erf}'(0)=2/\sqrt{\pi}$. Direct aliasing to \code{std::erf} is therefore invalid.
	
	\paragraph{\bfi{Power-family semantics}}
    
	The four power functions obey distinct \texttt{GAMS} zero-base and domain conventions \cite{gams_parameters}:
	\[
	\operatorname{power}(0,N)=\begin{cases}0,&N>0,\\1,&N=0,\\\text{undef.},&N<0\end{cases}\,,\quad
	\operatorname{rpower}(0,b)=\begin{cases}0,&b>0,\\1,&b=0,\\\text{undef.},&b<0\end{cases}\,,\]
and
\(\operatorname{vcpower}(0,0)=1\),
\(\operatorname{cvpower}(0,b)=0\) for all \(b\in\R\).
Preserving these distinctions requires verified lowering or specialized handling rather than a single unguarded \code{POW} primitive. Updates to bound defaults or expression lowering require rebuilding saved benchmark records.
	Each component $F_i$ compiles into a \code{CompiledExpr} containing a root index and a \code{std::vector<Node>}, where each \code{Node} stores integer fields (\code{op}, \code{a}, \code{b}, \code{var}) and a double \code{value}. 
Children are emitted before parents, placing the array in topological 
forward-evaluation order, illustrated in Table~\ref{tab:compiled-expr-example}. 

	\begin{table}[htbp]
		\centering
		\caption{Conceptual node representation of $F(x_1,x_2)=x_1x_2+\sin(x_1)$.}
		\label{tab:compiled-expr-example}
		\begin{tabular}{rlllll}
			\toprule
			node & operation & child \(a\) & child \(b\) & variable & constant\\
			\midrule
			0 & \code{VAR} & -- & -- & \(x_1\) & --\\
			1 & \code{VAR} & -- & -- & \(x_2\) & --\\
			2 & \code{MUL} & 0 & 1 & -- & --\\
			3 & \code{SIN} & 0 & -- & -- & --\\
			4 & \code{ADD} & 2 & 3 & -- & --\\
			\bottomrule
		\end{tabular}
	\end{table}

Table~\ref{tab:operation-codes} lists the v1.1 opcodes.
	
	\begin{table}[htbp]
		\centering
		\caption{Documented v1.1 operation codes.}
		\label{tab:operation-codes}
		\small
		\begin{tabular}{rll@{\qquad}rll}
			\toprule
			code & name & operation & code & name & operation\\
			\midrule
			0 & \code{CONST} & constant & 16 & \code{MAX} & maximum\\
			1 & \code{VAR} & variable & 17 & \code{SINH} & hyperbolic sine\\
			2 & \code{ADD} & \(a+b\) & 18 & \code{COSH} & hyperbolic cosine\\
			3 & \code{SUB} & \(a-b\) & 19 & \code{TANH} & hyperbolic tangent\\
			4 & \code{MUL} & \(ab\) & 20 & \code{ASIN} & inverse sine\\
			5 & \code{DIV} & \(a/b\) & 21 & \code{ACOS} & inverse cosine\\
			6 & \code{POW} & integer power  & 22 & \code{ATAN} & inverse tangent\\
			7 & \code{NEG} & \(-a\) & 23 & \code{LOG10} & \(\log_{10}a\)\\
			8 & \code{EXP} & \(e^a\) & 24 & \code{SIGN} & sign\\
			9 & \code{LOG} & \(\log a\) & 25 & \code{MOD} & remainder\\
			10 & \code{SQRT} & \(\sqrt a\) & 26 & \code{SQR} & \(a^2\)\\
			11 & \code{SIN} & \(\sin a\) & 27 & \code{ERF} & $\operatorname{erf}(a)$\\
			12 & \code{COS} & \(\cos a\) & 28 & \code{FLOOR} & floor\\
			13 & \code{TAN} & \(\tan a\) & 29 & \code{CEIL} & ceiling\\
			14 & \code{ABS} & \(|a|\) & 30 & \code{ROUND} & rounding\\
			15 & \code{MIN} & minimum & 31 & \code{TRUNC} & truncation\\
			32 & \code{RPOWER} & real power&
			33 & \code{VCPOWER} & const. exponent\\
			34& \code{CVPOWER} & const. base &
			35& \code{ERRORF} & normal CDF\\
			\bottomrule
		\end{tabular}
	\end{table}
	\subsection{MCP model selection and equation--variable matching}
	
	The parser requires exactly one case-insensitive ``\lstinline[style=gamsstyle]|Solve modelName using MCP|'' statement and one matching scalar \code{Model} declaration, rejecting missing, duplicate, or multiple selections. Models may list explicit pairs (\code{e1.x1}), mixed pairs and bare rows (\code{e1.x1, e2, e3}), or \code{all} (capturing equations declared prior to the \code{Model} statement \cite{gams_modelsolve}). Duplicate row or column matches are rejected.
	
	The full scalar vector $z\in\R^{n_{\mathrm{full}}}$ retains all declared variables for evaluation, whereas the reduced MCP vector $x\in\R^n$ ($n\le n_{\mathrm{full}}$) omits unused variables, unmatched fixed constants, and removed fixed pairs \cite{gams_modelsolve}. The mapping $\pi:\{1,\ldots,n\}\to\{1,\ldots,n_{\mathrm{full}}\}$ is stored in \code{P.activeToFull} (zero-based in \texttt{C++}, one-based in \texttt{MATLAB}).
	
	The parser constructs the reduced MCP in nine steps:
	\begin{enumerate}
		\item Select the unique \code{Model} and \code{Solve ... using MCP} pair.
		\item Install explicit \code{equation.variable} pairs, rejecting duplicates.
		\item Reject incompatible explicit pairs: \code{=G=} with upper-only variables and \code{=L=} with lower-only variables.
		\item Remove explicitly matched fixed pairs ($l_j=u_j\in\R$), normalizing their substitution value to that bound.
		\item Re-identify variables occurring in surviving selected equations; omit unused declarations.
		\item Retain unmatched used fixed variables as constants; reject unmatched used variables that are bounded but not fixed, leaving only unmatched free variables ($l_j=-\Inf, u_j=+\Inf$).
		\item Verify that all remaining unmatched rows have sense \code{=E=} and match the count of unmatched free variables.
		\item Deterministically pair unmatched equality rows (in model order) with unmatched free variables (in declaration order).
		\item Order MCP variables by full-variable declaration order, align paired rows accordingly, and verify a square system.
	\end{enumerate}
	
	Diagnostic metadata records how pairs were resolved: \code{explicit}, \code{explicit-active-subset} (strict variable subset due to fixed or unused variables), \code{explicit-plus-free-auto}, or \code{free-auto-from-all}; see  Appendix~\ref{app:examples}.
	
	Beyond rejecting incompatible \code{=G=}/upper-only and \code{=L=}/lower-only explicit pairs and enforcing \code{=E=}, the parser does not replicate every \texttt{GAMS} \code{REDEF} diagnostic \cite{gams_modelsolve,path_manual}.
\section{System architecture, evaluation, and differentiation}
	\label{sec:architecture-evaluation}
	
	We trace the system architecture, portability contracts, \texttt{MATLAB} \texttt{MEX} serialization, mapping evaluation, reverse-mode differentiation, and numerical safeguards.
	
	\subsection{Architecture and portability}
	\label{subsec:portable-library}
	
	The \texttt{C++17} parser, matching, evaluation, and differentiation core is decoupled from host-specific marshalling (\texttt{MATLAB} \texttt{MEX} and shared-library bindings for \texttt{MATLAB}/\texttt{Octave}, \texttt{Python}, and \texttt{Julia}). In the \texttt{MATLAB} \texttt{MEX} route,
	\[
	\boxed{
		\text{scalarized \texttt{GAMS} file}
		\longrightarrow
		\text{\texttt{C++} parse \& compile}
		\longrightarrow
		(x_0,l,u,P)
		\longrightarrow
		\{F(x),J(x)\}
	}
	\]
	via ``\lstinline[style=matlabstyle]|[x0,l,u,P] = gms_init_mex('problem.gms');|'', ``\lstinline[style=matlabstyle]|F = gms_F_mex(P,x);|'', and ``\lstinline[style=matlabstyle]|J = gms_J_mex(P,x)|''. The matrix $J$ is a classical Jacobian only under smooth-computation conditions; at nonsmooth points it follows documented graph conventions. Table~\ref{tab:source-files} summarizes the source files.
	
\begin{longtable}{>{\raggedright\arraybackslash}p{0.38\linewidth} >{\raggedright\arraybackslash}p{0.57\linewidth}}
	\caption{Source files and their principal purposes.}\label{tab:source-files}\\
	\toprule
	File & Purpose \\
	\midrule
	\endfirsthead
	\toprule
	File & Purpose \\
	\midrule
	\endhead
	\bottomrule
	\endfoot
	\code{gms\_mcp\_core.hpp} & Standalone parser, lexer, recursive-descent compiler, MCP matching, evaluator, validator, and reverse-mode differentiator. \\
	\addlinespace[3pt]
	\code{mex\_common.hpp} & \texttt{C++}/\code{mxArray} conversion, problem validation, MCP/full mappings, and expression serialization/reconstruction. \\
	\addlinespace[3pt]
	\code{gms\_init\_mex.cpp} & \texttt{MATLAB} entry point parsing a scalarized \code{.gms} file into $x_0$, $l$, $u$, $P$. \\
	\addlinespace[3pt]
	\code{gms\_F\_mex.cpp} & \texttt{MATLAB} entry point evaluating the MCP mapping $F$. \\
	\addlinespace[3pt]
	\code{gms\_J\_mex.cpp} & \texttt{MATLAB} entry point evaluating sparse reverse-mode derivatives. \\
	\addlinespace[3pt]
	\code{build\_gms\_mex.m} & \texttt{MATLAB} build script for the three \texttt{MEX} binaries (\texttt{C++17}). \\
	\addlinespace[3pt]
	\code{core\_test.cpp} & Standalone \texttt{C++} diagnostic for parsing and evaluating selected components and gradients. \\
	\addlinespace[3pt]
	\code{smoke\_v1.cpp} & Native batch sanity test for parsing, $F$ evaluation, and differentiation. \\
	\addlinespace[3pt]
	\code{test\_billups.m} & Small numerical regression test with bound-aware finite differences. \\
	\addlinespace[3pt]
	\code{test\_partial\_matching.m} & Regression test for reduced MCP subsets with unmatched fixed variables and rejection of unmatched bounded variables. \\
	\addlinespace[3pt]
	\code{test\_v1\_regressions.m} & Regressions for indented-star continuation, indexed-\texttt{GAMS} rejection, and free/equality auto-matching. \\
	\addlinespace[3pt]
	\code{test\_all\_gms\_crashdiag.m} & Batch \texttt{MATLAB} crash diagnostic isolating failures across initialization, $F$, and $J$ stages. \\
	\addlinespace[3pt]
	\code{build\_MCPLIB\_TE\_from\_GMS.m} & Utility populating the \texttt{TE} benchmark database from supported \texttt{GAMS}/\texttt{MEX} models. \\
	\addlinespace[3pt]
	\code{verify\_MCPLIB\_GMS\_TE.m} & Integration check for dimensions, $F$, sparse $J$, and matching metadata in \texttt{TE}. \\
\end{longtable}
	The \texttt{C++} core implements \code{Problem} and \code{CompiledExpr} structures, parsing, variable reduction, numerical evaluation, and reverse accumulation. The \texttt{MATLAB} layer handles \code{mxArray} conversions, one-based indexing, and sparse assembly; thus, the serialized structure $P$ is \texttt{MATLAB}-specific rather than a language-neutral interchange format. Host bindings adapt array layouts and indexing while preserving MCP variable order, bounds, signs of $F$, and derivative conventions.
	
	For each supported file $g$, initialization produces the mathematical problem record
	\[ \mathcal{B}(g)=(\mathrm{id},n,x_0,l,u,\pi,\mathcal{E},\mathcal{M},\mathcal{T}), \]
	where $\mathrm{id}$ is the problem identifier; $n$, $x_0$, $l$, and $u$ are the MCP dimension, initial point, and bounds; $\pi$ maps MCP indices to full-variable indices; $\mathcal{E}$ holds compiled expressions for $F$ and fixed full-space values; $\mathcal{M}$ stores matching diagnostics; and $\mathcal{T}$ holds optional NCP transformation metadata. Omitting $\mathrm{id}$ and $\mathcal{T}$ yields the evaluation record $\mathcal{P}=(n,x_0,l,u,\pi,\mathcal{E},\mathcal{M})$ with callbacks $\operatorname{value}_{\mathcal{B}}(x)=F(x)$ and $\operatorname{derivative}_{\mathcal{B}}(x)=J(x)$ on $\mathcal{D}$.
	
	\paragraph{\bfi{Construction, evaluation, and storage}}
    
	During evaluation, the MCP vector $x$ is inserted into the full vector alongside fixed full-space values to compute $F(x)$ and sparse derivatives. Unlike the \texttt{MEX} route—which deserializes \code{P.code} on every call—the shared library maintains a native problem representation. While \code{TE.mat} and the native library exist today, a versioned, language-neutral manifest remains future work.
	
\paragraph{\bfi{Available interfaces and verification}}

Table~\ref{tab:interface-verification}
	summarizes the available software interfaces and
	their reported verification coverage.
The \texttt{Python} (\texttt{ctypes}) and
\texttt{Julia} bindings wrap the shared \texttt{C++}
library rather than generating native host-language
expressions.

\begin{table*}[htbp]
	\centering
\caption{Available software interfaces
			and reported verification coverage.}
	\label{tab:interface-verification}
	\small
	\setlength{\tabcolsep}{5pt}
	\begin{tabularx}{\linewidth}{
			>{\raggedright\arraybackslash}p{0.25\linewidth}
			>{\raggedright\arraybackslash}p{0.31\linewidth}
			>{\raggedright\arraybackslash}X}
		\toprule
		Component & Available source & Reported verification \\
		\midrule
		\texttt{C++17} native evaluator & \code{gms\_api.cpp}, CLI tools & Clean \texttt{CMake} build; \texttt{CSR} sanity test; independent \texttt{GAMS} $F$/$J$ validation \\
		\addlinespace[3pt]
		\texttt{Octave}/\texttt{MATLAB} bridge & \code{GMSbridge.m} & Native sparse sanity test; dimension-limited evaluations \\
		\addlinespace[3pt]
		\texttt{MATLAB}/\texttt{MEX} evaluator & \code{gms\_standalone\_mex/} & Parser and benchmark checks verified \\
		\addlinespace[3pt]
		\texttt{Python} interface & \code{gms\_portable.py}, \code{gms\_matrix\_py.py} & Core sanity tests and full NCP evaluation passed; limited cross-language parity verified \\
		\addlinespace[3pt]
	\texttt{Julia} interface &
		\code{GMSPortable.jl}, \code{gms\_matrix\_jl.jl} &
		Native matrix export and NCP regression verified \\
		\addlinespace[3pt]
		Cross-language parity & \code{TESTall\_multilang.m}, \code{RUN\_MULTILANG.m} & Limited-size parity verified; benchmark-wide parity remains open \\
		\bottomrule
	\end{tabularx}
\end{table*}

\paragraph{\bfi{Equivalent-library acceptance test}}

A norm-based criterion for agreement
	between backends $A$ and $B$ on $g$
requires matching metadata, bounds,
and variable order, and the following
	inequalities at saved admissible points $x^{(k)}$:
	\[
		\|F_A(x^{(k)})-F_B(x^{(k)})\|_\infty \leq \tau_F^{(k)},\qquad
		\|J_A(x^{(k)})-J_B(x^{(k)})\|_\infty \leq \tau_J^{(k)},
	\]
	where $\tau_F^{(k)}=a_F+r_F\max\{\|F_A(x^{(k)})\|_\infty,\|F_B(x^{(k)})\|_\infty\}$ and $\tau_J^{(k)}=a_J+r_J\max\{\|J_A(x^{(k)})\|_\infty,\|J_B(x^{(k)})\|_\infty\}$ use the matrix infinity norm. Sparse matrices are compared after reconciling index bases, summing duplicates, and removing numerical zeros. The implemented cross-language diagnostics
		use elementwise mixed absolute and relative
		tolerances (respective defaults $10^{-10}$ and $10^{-9}$),
		and permit matching nonfinite entries. Because all bindings share one \texttt{C++} core, cross-language checks test adapters and marshalling; source-model fidelity requires independent references (such as \texttt{GAMS}).
	\subsection{Problem serialization and mapping evaluation}
	
	The parser populates \code{struct Problem} (\code{filename}, MCP/full names, initial points, bounds, \code{activeToFull}, \code{equationsByVar}, and \code{matchingMode}). \code{gms\_init\_mex} exports $x_0, l, u$ and the scalar \texttt{MATLAB} structure $P$ (Table~\ref{tab:matlab-struct-P}), which should be treated as an opaque product rather than a manually editable API.
	
\begin{table}[htbp]
	\centering
	\caption{Fields of the \texttt{MATLAB} problem structure $P$.}
	\label{tab:matlab-struct-P}
	\small
	\setlength{\tabcolsep}{5pt}
	\begin{tabularx}{\linewidth}{
			>{\raggedright\arraybackslash}p{0.26\linewidth}
			>{\raggedright\arraybackslash}X}
		\toprule
		Field & Meaning \\
		\midrule
		\code{magic} & Signature string \code{gms-standalone-mcp-v1.1}. \\
		\code{filename} & Source \code{.gms} filename. \\
		\code{n}, \code{m} & Number of MCP variables and equations ($m = n$). \\
		\code{nFull} & Number of full scalar variables. \\
		\code{varNames}, \code{fullVarNames} & Names of MCP and full scalar variables. \\
		\code{eqNames} & Selected equations reordered to MCP variable order. \\
		\code{sense} & Equation senses (\code{E}, \code{G}, \code{L}, or \code{N}). \\
		\code{matchingMode} & Diagnostic matching mode string. \\
		\code{activeToFull} & One-based index map from MCP to full variables. \\
		\code{fullX0} & Full-space evaluation base with fixed entries set to their common bounds. \\
		\code{code} & Cell array of serialized expression matrices ($k \times 5$ real arrays). \\
		\bottomrule
	\end{tabularx}
\end{table}
	
	Each cell of \code{P.code} is a $k\times 5$ matrix storing \code{[op, a, b, var, value]} with one-based child/variable indices ($0$ if unused) and the root in row $k$. During callbacks, each matrix is converted back into a \code{CompiledExpr} and validated.
	
	Storing problem state in \code{MATLAB}-owned $P$ avoids persistent native handles, manual destroy calls, stale pointers upon saving/copying, and \code{clear mex} reloads. Consequently, \code{gms\_F\_mex} and \code{gms\_J\_mex} eliminate text parsing per call while still reconstructing lightweight expression graphs from \code{P.code}.
	
	Calling \code{F = gms\_F\_mex(P,x)} executes four steps:
	\begin{enumerate}
		\item \textbf{Validation:} Verifies the signature, dimensions, index maps, and reconstructed expression graph topologies. 
		\item \textbf{Full-space expansion:} Initializes \code{fullX = P.fullX0} (which already holds normalized fixed values) and overwrites \code{fullX[activeToFull[i]] = x[i]}, forming $z(x)$ so that $F_i(x)=\widetilde{F}_i(z(x))$,  where $\widetilde F_i$ denotes the full-space expression.
		\item \textbf{Reconstruction:} Rebuilds and validates each row's \code{CompiledExpr} from \code{P.code}.
		\item \textbf{Forward evaluation:} Evaluates nodes sequentially in array order and returns the root values as $F(x)$.
	\end{enumerate}
	\subsection{Reverse-mode differentiation and sparse assembly}
	\label{subsec:reverse-mode}
	
	\paragraph{\bfi{Independent derivative verification}}
    
	We validated the derivative evaluator against
	independent \texttt{GAMS} references
	(528 $F$-value and 527 classical Jacobian comparisons)
	and performed bound-aware finite-difference
	diagnostics across six representative problems.
	An additional directional derivative diagnostic
	using Mitchell's \texttt{gradCheck}
	\cite{mitchell_gradcheck} completed 25 trials
	(Appendix~\ref{app:derivative-validation}).
	
	For each row $F_i$, \code{J = gms\_J\_mex(P,x)} computes node values forward and propagates reverse adjoints $\bar{v}_k$ backward from $\bar{v}_{\mathrm{root}}=1$ \cite{griewank_walther} (e.g., for $y=ab$, $\bar{a}\mathrel{+}=\bar{y}b$ and $\bar{b}\mathrel{+}=\bar{y}a$; for $y=e^a$, $\bar{a}\mathrel{+}=\bar{y}e^a$), accumulating contributions at variable nodes.
	
	When all evaluated primitives are differentiable with finite forward and reverse values, reverse accumulation yields the classical Jacobian up to floating-point error. For locally Lipschitz primitives
	(\code{abs}, \code{min}, \code{max}), reverse mode
	 selects an element of a conservative
		field under the applicable calculus assumptions
	of Bolte and Pauwels \cite{bolte_pauwels_conservative},
	which need not belong to the Clarke generalized
	Jacobian of the composed mapping. Discontinuous primitives (\code{sign}, \code{floor}, \code{ceil}, \code{round}, \code{trunc}, and \code{mod} at jumps) never occurred in the 598 audited \texttt{MCPLIB} files and carry no generalized-derivative claim.
	
	Specifically, \code{abs(0)} propagates $0$; binary \code{min}/\code{max} ties split weights $1/2$ each (so chained multi-argument ties can yield $1/4, 1/4, 1/2$); rounding/sign primitives propagate $0$; 
\texttt{mod(a,b)} ($b\neq 0$) uses factors $1$ and $-\mathrm{trunc}(a/b)$;  and power derivatives follow the
	function-specific domain and exponent conventions. For example, $f(t)=t+\max\{\max\{t,0\},-t\}-|t|\equiv t$ is identically $t$ and therefore has $f'(0)=1$. At $t=0$, the inner maximum has propagated derivative $1/2$, while the outer maximum has propagated derivative $-1/4$; with the zero convention for $|t|$, the resulting derivative is $1-1/4-0=3/4$. Source-specific power rules
	(e.g., $\partial_b\operatorname{cvpower}(0,b)=0$
	and $N=0$ integer powers) are handled by the
	dedicated power opcodes and derivative rules.
	
	Full-variable adjoints $d_i$ are restricted to MCP columns via $J_{ik}=d_{i,\pi(k)}$, discarding fixed/unused variables and summing repeated occurrences. Numerical zeros are dropped, while finite nonzeros and \code{NaN}/\code{Inf} entries are retained. The \texttt{MEX} route assembles sparse
	\texttt{CSC} matrices using zero-based
		internal indices, while the shared library emits canonical zero-based \texttt{CSR} arrays ($p, c, v$). Because sparsity is numerical rather than structural (e.g., $f(t)=t^2$ drops its entry at $t=0$), nonzeros vary by point.
	
	\subsection{Numerical-domain handling and safeguards}
	
	\texttt{MEX} wrappers catch \texttt{C++} exceptions, but floating-point domain errors (such as $\log$, $\sqrt{\cdot}$, division by zero, or noninteger powers) propagate \code{NaN} or \code{Inf} silently into $F$ and sparse $J$. Solver wrappers requiring hard rejection should check \code{any(\textasciitilde isfinite(F(:)))}
	and
	\code{any(\textasciitilde isfinite(nonzeros(J)))} explicitly.
	
	To protect host processes from malformed inputs, the parser enforces the limits in Table~\ref{tab:safety-limits} alongside checks on dimensions, opcodes, topological order, index bounds, and $l\le u$. Deserialization of \code{P.code} validates 
	integer fields before conversion, including
	integrality and range checks. Nevertheless, $P$
	is an internal representation and should not be
	treated as a hardened public interchange format. See Appendix~\ref{app:build}. 
	
	\begin{table}[htbp]
		\centering
		\caption{Safety limits in the parser and evaluator.}
		\label{tab:safety-limits}
		\begin{tabular}{lr}
			\toprule
			Quantity & Current limit\\
			\midrule
			\texttt{GAMS} file size & \(512\) MiB\\
			number of statements & \(5{,}000{,}000\)\\
			number of variables & \(5{,}000{,}000\)\\
			number of equations & \(5{,}000{,}000\)\\
			characters in one equation expression & \(64\) MiB\\
			nodes in one compiled equation & \(10{,}000{,}000\)\\
			recursive expression nesting & \(512\)\\
			\bottomrule
		\end{tabular}
	\end{table}
\section{MCP-to-NCP reformulation}
	\label{sec:ncp}
	
	When every reduced MCP variable has exactly one finite bound, an affine change of variables yields an equivalent standard NCP of identical dimension $n$, making those instances directly accessible to NCP solvers via existing MCP callbacks. General MCPs—including excluded free or double-bounded instances—instead share the natural residual $R_{\mathrm{MCP}}(x)=x-\Pi_{[l,u]}(x-F(x))$.
	
	\subsection{Admissible bounds and affine transformation}
	
	Define $S=\operatorname{diag}(s_1,\ldots,s_n)$ and $c\in\mathbb{R}^n$ via
	\[
	(s_i,c_i)=
	\begin{cases}
		(+1,l_i), & l_i\in\mathbb{R},\quad u_i=+\infty,\\
		(-1,u_i), & l_i=-\infty,\quad u_i\in\mathbb{R}.
	\end{cases}
	\]
	Define the transformed evaluation domain by $\mathcal{D}_{\mathrm{NCP}}=\{y\in\mathbb{R}^n:c+Sy\in\mathcal{D}\}$. Substituting the bijection $x=c+Sy \iff y=S(x-c)$ ($y\geq 0$) poses $0\le y\perp G(y)\ge 0$ on $\mathbb{R}_+^n\cap\mathcal{D}_{\mathrm{NCP}}$, yielding the transformed mapping, Jacobian, and natural residual
	\[
	G(y)=SF(c+Sy),\qquad
	J_G(y)=SJ_F(c+Sy)S,\qquad
	R_{\mathrm{NCP}}(y)=SR_{\mathrm{MCP}}(c+Sy),
	\]
	with one-to-one solution correspondence and derivative conventions inherited from the MCP callback. For example, with $l=(2,-\infty)^\top$, $u=(+\infty,5)^\top$, $c=(2,5)^\top$, $S=\operatorname{diag}(1,-1)$, and $F(x)=\bigl[\begin{smallmatrix}2&3\\-5&7\end{smallmatrix}\bigr](x-c)+\bigl[\begin{smallmatrix}1\\-2\end{smallmatrix}\bigr]$, we obtain $G(y)=\bigl[\begin{smallmatrix}2&-3\\5&7\end{smallmatrix}\bigr]y+\bigl[\begin{smallmatrix}1\\2\end{smallmatrix}\bigr]$ and $J_G(y)=\bigl[\begin{smallmatrix}2&-3\\5&7\end{smallmatrix}\bigr]$, exposing both row and column sign factors.
	
	\subsection{Initial point projection and corpus classification}
	
	Projecting $y_0^{\mathrm{raw}}=S(x_0-c)$ onto $\mathbb{R}_+^n$ gives the bound-feasible starting point
	\[
	y_0=\max\{y_0^{\mathrm{raw}},0\}=\max\{S(x_0-c),0\}
	\qquad
	\bigl(c+Sy_0=\Pi_{[l,u]}(x_0)\bigr).
	\]
	Instances with free or finite double-bounded MCP variables are excluded. 
Across the 597 supported MCPs (Table~\ref{tab:ncp-bound-audit}), 333 satisfy the one-sided condition: 269 are already native NCPs ($c=0, S=I$) and 64 require nonzero lower-bound shifts ($S=I$), with zero corpus instances requiring upper-bound reflection. In this 333-instance audit, four problems required projecting 18 components (maximum correction $2.0\times 10^{-5}$). 
Additional \texttt{MEX} NCP database implementation details appear in Section~\ref{sec:interfaces-usage}.

	\begin{table}[htbp]
		\centering
		\caption{Reported bound classification of the 597 supported MCP instances for the same-dimension NCP transformation.}
		\label{tab:ncp-bound-audit}
		\begin{tabular}{lr}
			\toprule
			Category & Number of problems\\
			\midrule
			Native NCP & 269\\
			Lower-bound shift & 64\\
			Upper-bound reflection & 0\\
			Accepted NCP total & 333\\
			Double-bounded MCP skipped & 77\\
			MCP containing free MCP variables skipped & 187\\
			\bottomrule
		\end{tabular}
	\end{table}
\section{Computational validation and diagnostics}
	\label{sec:validation}
	
	We distinguish five levels of evidence: parser/matching construction, finite numerical evaluation, host-adapter parity, derivative accuracy, and source-model fidelity. Aside from the independent \texttt{GAMS} checks, finite-difference checks, and portable \texttt{CSR} diagnostics below, historical \texttt{MATLAB}/\texttt{MEX} counts must be tied to their respective software revisions. No complementarity solvers were invoked in these evaluation-only audits.
	
	\subsection{Native sanity tests, parser regressions, and crash diagnostics}
	
	The standalone \texttt{C++} binaries \code{core\_test.cpp} and \code{smoke\_v1.cpp} verify parsing, $F$-evaluation, and differentiation outside \texttt{MATLAB}, isolating native core issues from \texttt{MEX} marshalling.
	Historical runs of \code{test\_v1\_regressions.m} and \code{test\_partial\_matching.m} verified indented-star multiplication, indexed-\texttt{GAMS} rejection, free/equality auto-matching, removal of matched fixed pairs, sense/bound incompatibility rejection, case-insensitive model selection, constant retention for unmatched fixed variables, and rejection of unmatched bounded variables. The additional regression suite
	\code{test\_scalar\_semantics.py} passed all 11 tests
	covering scalar parsing, operator precedence,
	directive rejection, fixed-variable restoration,
	matching, distinct power conventions, \code{errorf},
	and nonsmooth derivative conventions; see
	Appendix~\ref{app:regression}.
	
	During batch runs, \code{test\_all\_gms\_crashdiag.m} flushes persistent checkpoints prior to initialization, $F$-evaluation, and $J$-evaluation to localize native crashes to specific problems and execution stages.
	
	\subsection{Benchmark construction and derivative validation}
	
	In Table~\ref{tab:te-full-build}, all but one \code{.gms} file converted without failure; the sole skipped file, \code{pies.gms}, contained indexed syntax (its scalarized counterpart \code{pies1.gms} succeeded). There were 161 informational matching warnings: 154 \code{explicit-active-subset}, one \code{explicit-plus-free-auto}, and six \code{free-auto-from-all}.
	
	\begin{table}[htbp]
		\centering
		\caption{Historical results for the \texttt{TE.mat} database.}
		\label{tab:te-full-build}
		\begin{tabular}{lr}
			\toprule
			Quantity & Result\\
			\midrule
			Files examined & 598\\
			\texttt{TE} entries added & 597\\
			Indexed \texttt{GAMS} files intentionally skipped & 1\\
			Conversion failures among supported inputs & 0\\
			\bottomrule
		\end{tabular}
	\end{table}
	
	Historical \texttt{MATLAB}/\texttt{MEX} verification confirmed dimension agreement, projected starts $y_0=\max\{S(x_0-c),0\}$, bounds $[0,+\infty)$, metadata consistency, and the identities $G(y)=SF(c+Sy)$ and $J_G(y)=SJ_F(c+Sy)S$ across all 333 eligible NCPs. Because all 333 corpus instances satisfy $S=I$, upper-bound reflection is tested via the hand-derived mixed reference in Section~\ref{sec:ncp} and Appendix~\ref{app:examples}.
	
	To verify derivative accuracy independently (Appendix~\ref{app:derivative-validation}), \texttt{GAMS}/\texttt{CONVERT} generated 528 reference evaluations out of the 597 scalarized MCPs (69 exceeded the installed demo-license size limit, with zero generation failures; Table~\ref{tab:gams-independent-validation}). All 528 $F$-comparisons passed the cancellation-safe row-scaled acceptance threshold ($e_F\le 10^{-10}$), with a maximum observed row-scaled discrepancy of $4.34\times 10^{-15}$, and all 527 classical Jacobian comparisons passed the threshold $e_J\le 10^{-10}$, with a maximum observed scaled discrepancy of $2.48\times 10^{-14}$. Bound-aware finite-difference diagnostics across
	six problems were completed in 
	\texttt{Python} and \texttt{MATLAB}/\texttt{MEX},
	with 849 resolved column evaluations
	per implementation across three
	step scales. At the nominal scale, 252 two-sided
	and 31 one-sided columns were evaluated, with
	respective maximum scaled errors of $6.79\times10^{-9}$
	and $6.06\times10^{-6}$.
	No numerical acceptance threshold
	was imposed.

The archived independent reference comparisons
were subsequently reproduced using
\texttt{GAMS}~54.7.0 on \texttt{Linux}.
Fresh reference generation retained the original
comparison coverage of 528 mapping evaluations
and 527 classical Jacobians, with the same reported
maximum scaled errors and 69 demo-license exclusions.
	
	\begin{table}[htbp]
		\centering
		\caption{Independent validation against \texttt{GAMS} reference evaluations.}
		\label{tab:gams-independent-validation}
		\small
		\begin{tabular}{lr}
			\toprule
			Validation item & Result\\
			\midrule
			Scalarized MCP problems & 597\\
			\texttt{GAMS} reference generation attempted & 597\\
			\texttt{GAMS} references generated & 528\\
			Not generated due to demo-license size limit & 69\\
			\(F\)-value comparisons & 528\\
			Classical Jacobian comparisons & 527\\
			Nonfinite/nonclassical Jacobian cases & 1\\
			\(F\)-value comparison failures & 0\\
			Classical Jacobian comparison failures & 0\\
			Comparison/parser errors & 0\\
			Maximum raw \(F\)-value scaled error & $5.01\times10^{-6}$\\
			Maximum row-scaled \(F\)-value error & $4.34\times10^{-15}$\\
			Maximum classical Jacobian scaled error & $2.48\times10^{-14}$\\
			\bottomrule
		\end{tabular}
	\end{table}
	\subsection{Portable sparse-Jacobian and NCP evaluation diagnostics}
	\label{subsec:portable-ncp-results}
	
	The native shared-library evaluator exports zero-based \texttt{CSR} arrays—row pointers $p\in\mathbb{Z}_{\ge 0}^{n+1}$, column indices $c$, and values $v$—such that $J_{i+1,c_k+1}=v_k$ for $p_i\le k<p_{i+1}$ and $p_{i+1}-p_i=\operatorname{nnz}(J_{i+1,:})$ without forming intermediate matrices. Host adapters convert indices to one-based (\texttt{Octave}/\texttt{MATLAB}, \texttt{Julia}) or zero-based (\texttt{SciPy}) formats, and diagnostics report $\|F(x)\|_\infty$ and the induced norm $\|J(x)\|_\infty=\max_i\sum_j|J_{ij}(x)|$.
	
	As shown in Table~\ref{tab:portable-special-cases}, the resource eligibility rule $n<10{,}000$ to the 597 supported MCPs excludes five large instances, while 589 of the remaining 592 instances yield finite $F$ and sparse $J$ at their supplied starting points and three become finite after a bound-aware interior perturbation ($\delta=10^{-6}$).
	
	\begin{table}[!htbp]
		\caption{Special cases in the 597-instance audit: large instances excluded by $n \ge 10{,}000$ and originally nonfinite instances evaluated after an interior perturbation ($\delta=10^{-6}$).}
		\label{tab:portable-special-cases}
		\centering\small
		\begin{tabular}{llrrr}
			\toprule
			Diagnostic status & Problem identifier & \(n\) & \(\|F\|_\infty\) & \(\|J\|_\infty\)\\
			\midrule
			\multirow{5}{*}{Excluded (\(n\ge 10{,}000\))}
			& \texttt{opt\_cont5111\_defx0} & 16,384 & -- & --\\
			& \texttt{tinloilp1\_defx0} & 25,597 & -- & --\\
			& \texttt{tinloilp2\_defx0} & 26,065 & -- & --\\
			& \texttt{tinloilp3\_defx0} & 25,201 & -- & --\\
			& \texttt{tinloilp4\_defx0} & 33,121 & -- & --\\
			\midrule
			\multirow{3}{*}{Interior recovery (\(\delta=10^{-6}\))}
			& \texttt{pgvon1052\_defx0} & 105 & 12.2158568 & 65209.1656\\
			& \texttt{pgvon1062\_defx0} & 106 & 24.3396027 & 65209.1973\\
			& \texttt{spillmcp1\_defx0} & 110 & 8.46092099 & 501\\
			\bottomrule
		\end{tabular}
	\end{table}
	
	A complete \texttt{Python} batch audit via \code{run\_ncp\_reports.py} applied the dimension filter ($n<10{,}000$) before classifying the 592 remaining MCPs into 333 eligible one-sided NCPs, 76 double-bounded MCPs, and 183 free-variable MCPs (the difference from the full-collection counts of 77 and 187 in Table~\ref{tab:ncp-bound-audit} reflects one double-bounded and four free-variable instances excluded by the dimension rule). At bound-projected starts $y_0=\max\{S(x_0-c),0\}$, 332 of the 333 NCPs evaluated finitely and one (\code{spillmcp1\_defx0}) was nonfinite; replacing zero coordinates of $y_0$ by $\delta=10^{-6}$ yielded finite evaluations for all 333 NCPs and generated the corresponding \texttt{LaTeX}/\texttt{PDF} reports.

	\subsection{Scope of validation evidence and performance considerations}
	
	Combined with the portable \texttt{CSR} evaluations and the independent \texttt{GAMS} comparison of 528 mapping evaluations and 527 classical Jacobians, our evidence confirms pointwise accuracy on the license-accessible subset and internal wrapper consistency. It does not establish fidelity for the 69 license-excluded models, untested points, or full \texttt{Python}/\texttt{Julia} cross-language parity, nor does it systematically assess solver convergence. Reproducible records must pin software revisions, source checksums, exact test points (original, projected, or interior), and tolerances.
	
	While the framework parses text only once
		per problem initialization and reverse accumulation
		avoids finite differences, \texttt{MEX} callbacks
	reconstruct and validate \code{CompiledExpr} graphs
	from \code{P.code} on every invocation, whereas the
	shared library retains native objects. Because no systematic performance benchmarks were
		conducted in this evaluation-focused study, we make
	no speedup claims; future profiling should separately
measure parsing, deserialization, $F$-evaluation, reverse accumulation, sparse assembly, and peak memory.
	
	The final release verification was performed on
	December~2, 2026, using \code{VERIFY\_ALL.py}.
	All 40 verification stages passed, with no failed
	or skipped stages. This included distribution
	integrity, native compilation and regression tests,
	full MCP and NCP evaluation audits, \texttt{MATLAB}/
	\texttt{MEX}, \texttt{GNU Octave}, \texttt{Python},
	and \texttt{Julia} workflows, finite-difference
	diagnostics, external \texttt{gradCheck}, and 
	independent \texttt{GAMS} reference generation.

Cross-language parity was restricted to the first
10 benchmark records and a dense dimension limit
of $n\le350$. Each of the \texttt{MATLAB} and
\texttt{GNU Octave} parity runs recorded 24 passing backend-point records and
18 dimension-based skips.
Thus, successful release verification does not
imply exhaustive cross-language parity.

\section{Software interfaces and package usage}
	\label{sec:interfaces-usage}
	
	The native shared library and the
\texttt{MATLAB}/\texttt{MEX} gateway provide mapping
and derivative evaluations using the internal
representations in
Section~\ref{subsec:portable-library}. Reproducing reported outputs for \texttt{gms\_portable} v1 (checksums in \texttt{SHA256SUMS.txt}) requires matching software revisions, build environments, exact evaluation points, and output records; replacing \code{/path/to/gms\_portable} with the
local root in the commands below.
	
\subsection{Reproducibility and host representations}	

	\paragraph{\bfi{Original \texttt{MATLAB} \texttt{MEX} representation}}
    
	Built via \code{gms\_standalone\_mex/build\_gms\_mex.m} (Appendix~\ref{app:build}), the \texttt{MEX} interface initializes problems with \code{[x0,l,u,P] = gms\_init\_mex('problem.gms')} and evaluates \code{F = gms\_F\_mex(P,x0)} and \code{J = gms\_J\_mex(P,x0)}, reconstructing native expression graphs from \code{P} on each call. Evaluating at $x_0$ does not guarantee bound feasibility or domain membership; exceptions and nonfinite values must be logged rather than conflated with projected or interior diagnostic points.
	
	\paragraph{\bfi{Available \texttt{MATLAB}/\texttt{Octave} portable bridge}}
    
	\code{GMSbridge.m} invokes the selected
		evaluation backend through an external process (e.g., \code{r=GMSbridge('cpp','gms\_standalone\_mex/billups1\_example.gms',...
        'Sparse',true)}). Reproducible diagnostics must record the selected evaluation point (original, projected, or interior), as this workflow computes $\|F(x)\|_\infty$ and the induced norm $\|J(x)\|_\infty=\max_i\sum_j|J_{ij}(x)|$ without invoking an MCP solver.
	
	\paragraph{\bfi{MCP-to-NCP evaluation wrappers}}
    
	For one-sided MCPs, $G(y)= SF(c+Sy)$ and $J_G(y)= SJ_F(c+Sy)S$ are implemented in \texttt{MEX} (\code{mcp\_to\_ncp\_transform.m}, \code{gms\_ncp\_F.m}, \code{gms\_ncp\_J.m}) and in the portable shared-library wrappers for \texttt{MATLAB}/\texttt{Octave} (\code{MCP2NCP.m}, \code{GMSNCPbridge.m}), \texttt{Python} (\code{gms\_ncp\_portable.py}), and \texttt{Julia} (\code{GMSNCPPortable.jl}). Portable NCP reports filter the 333 eligible instances on demand from the 597-entry MCP \code{TE.mat} database without requiring a separate NCP database.
	
	\subsection{Package layout, build requirements, and native sanity test}
	
	The native \texttt{Linux} build requires a \texttt{C++17} compiler and \texttt{CMake} $\ge 3.13$ (for \code{-S}/\code{-B}). Host interfaces require \texttt{Python}~$\geq 3.10$ (\texttt{NumPy}, \texttt{SciPy}), \texttt{Julia}~1.x (\texttt{SparseArrays}), \texttt{GNU Octave} or \texttt{MATLAB}, and \texttt{pdflatex} for \texttt{PDF} reports. Standalone evaluation requires neither a
	\texttt{GAMS} installation nor a \texttt{GAMS}
	license. Regenerating independent references requires
	a valid \texttt{GAMS} installation with
	\texttt{CONVERT} and \texttt{gdxdump}.
	Installation, licensing, runtime compatibility,
	and optional \texttt{gradCheck} instructions
	are provided in the unified \code{README.md}.
    Table~\ref{tab:package-contents} lists the package contents.
	
\begin{table}[htbp]
	\centering
	\caption{Principal documented files, directories, and optional workflow artifacts.}
	\label{tab:package-contents}
	\small
	\setlength{\tabcolsep}{5pt}
	\begin{tabularx}{\linewidth}{
			>{\raggedright\arraybackslash}p{0.42\linewidth}
			>{\raggedright\arraybackslash}X}
		\toprule
		File, directory, or generated artifact & Role \\
		\midrule
		\code{CMakeLists.txt} & Build configuration for \texttt{C++17} targets \\
		\code{gms\_api.cpp} & Native callable parser/evaluator \\
		\code{gms\_cli.cpp}, \code{gms\_matrix\_cli.cpp} & Native CLI evaluator and dense/sparse matrix exporter \\
		\code{gms\_portable.py}, \code{gms\_matrix\_py.py} & \texttt{Python} native wrapper and CLI matrix exporter \\
		\code{GMSPortable.jl}, \code{gms\_matrix\_jl.jl} & \texttt{Julia} native wrapper and CLI matrix exporter \\
		\code{GMSbridge.m} & \texttt{Octave}/\texttt{MATLAB} evaluation interface \\
		\code{RUN\_ALL.m}, \code{RUN\_REPORTS.m}, \code{STATlatex.m} & MCP evaluations and \texttt{CSV}/\texttt{LaTeX}/\texttt{PDF} report generators \\
		\code{RUN\_SPARSE\_REMAINING.m} & Interior diagnostics and dimensional exclusions \\
		\code{TESTbridge.m} & \texttt{Octave}/\texttt{MATLAB} bridge sanity tests \\
		\code{TESTall\_multilang.m}, \code{RUN\_MULTILANG.m} & Cross-language diagnostics (limited-size parity verified) \\
		\code{test\_portable.py} & \texttt{Python} native parser/evaluator regression \\
		\code{MCP2NCP.m}, \code{GMSNCPbridge.m} & One-sided transformation and \texttt{Octave} interface \\
		\code{TESTncp\_portable.m} & Algebraic and \texttt{CSR} NCP sanity tests \\
		\code{RUN\_NCP\_ALL.m}, \code{RUN\_NCP\_REPORTS.m} & NCP evaluation-only \texttt{CSV}/\texttt{TeX}/\texttt{PDF} workflow \\
		\code{gms\_ncp\_portable.py}, \code{run\_ncp\_reports.py} & \texttt{Python} NCP bindings and reporter \\
		\code{GMSNCPPortable.jl}, \code{test\_ncp\_portable.jl} & \texttt{Julia} NCP wrapper and verified regression \\
		\code{TE.mat}, \code{MCPLIB/} & 597-entry MCP database and scalarized \texttt{GAMS} inputs \\
		\code{gms\_standalone\_mex/} & \texttt{MEX} sources, NCP utilities, and derivative checks \\
		\code{results\_multilang\_TE\_all/}, \code{results\_ncp\_TE\_all/} & Archived original/interior MCP and NCP diagnostics \\
		\code{run\_derivative\_validation.py} & Finite-difference derivative-validation driver \\
	\code{README.md}, \code{VERSION} &
	Unified documentation and release identifier\\
		\code{RUN\_GAMS\_ALL\_MCP.sh}, \code{compare\_gams\_references.py} & Independent \texttt{GAMS} reference generation and $F, J$ comparison \\
	\code{gams\_reference/} &
	Optional external reference import directory
	(create if absent) \\
		\code{results\_gams\_reference\_all/} & Recorded independent \texttt{GAMS} comparison results \\
		\code{results\_derivative\_validation/} & Recorded finite-difference validation outputs \\
		\code{SHA256SUMS.txt} & SHA-256 checksums for distributed package files \\
		\code{VERIFY\_ALL.py} &
		Automated release verification and integrity checks \\
		
		\code{test\_scalar\_semantics.py} &
		Analytical scalar-semantics regressions \\
		
		\code{run\_mcp\_audit.py} &
		Native MCP metadata and sparse evaluation audit \\
		
		\code{RUN\_DERIVATIVE\_VALIDATION.m} &
		\texttt{MATLAB}/\texttt{MEX} finite-difference diagnostics \\
		
		\code{RUN\_GRADCHECK\_VALIDATION.m},
		\code{gms\_gradcheck\_callback.m} &
		External directional derivative diagnostics \\
		
		\code{audit\_MCPLIB\_NCP\_candidates.m} &
		NCP eligibility audit \\
		\bottomrule
	\end{tabularx}
\end{table}

	Configure, build, and run the native \texttt{CSR} sanity test from the package root:
	{\small\begin{verbatim}
cmake -S . -B build -DCMAKE_BUILD_TYPE=Release
cmake --build build -j2
./build/gms_matrix_cli --csr \
    gms_standalone_mex/billups1_example.gms \
    /tmp/gms_cpp_csr.txt
head -n 3 /tmp/gms_cpp_csr.txt
\end{verbatim}}
	This produces \code{libgms\_portable.so}, \code{gms\_cli}, and \code{gms\_matrix\_cli}, matching the analytical values $F(0)=-0.01$ and $J(0)=-2$ on the 1D example.
	\subsection{\texttt{Octave}/\texttt{MATLAB}, \texttt{Python}, and \texttt{Julia} workflows}
	
	\paragraph{\bfi{\texttt{Octave}/\texttt{MATLAB} workflow}}
    
	In \texttt{Octave} (\code{octave -{}-no-gui -{}-quiet}) or \texttt{MATLAB} at the package root, verify the bridge on \code{billups1\_example.gms}:
	{\small\begin{verbatim}
	r = GMSbridge('cpp','gms_standalone_mex/billups1_example.gms','Sparse',true);
	assert(issparse(r.J) && abs(r.F + 0.01)<1e-12 && norm(r.J + 2,inf)<1e-12);
	\end{verbatim}}
	Run a 10-problem test via \texttt{RUN\_ALL('MaxProblems', 10, 'BuildPDF', true, 'Verbose', true)} or the dimension-limited batch via \texttt{RUN\_ALL('MaxDimension', 10000, 'Sparse', true, 'BuildPDF', true, 'Verbose', true)}, which invokes \texttt{RUN\_REPORTS} and \texttt{STATlatex}. Outputs are written to
	\code{results\_mcp\_runs/} (\code{results\_norms.csv}, \code{results.tex}, \code{results.pdf}, and \code{results\_interior\_*} for $\delta=10^{-6}$), with the full batch recording
	the five \code{SKIP\_DIMENSION}
	and three original-point \code{NONFINITE} cases.

	Run \code{TESTncp\_portable} and verify the NCP bridge via:
	{\small\begin{verbatim}
	q = GMSNCPbridge('cpp','gms_standalone_mex/billups1_example.gms','Sparse',true);
	assert(issparse(q.JG) && abs(q.G + 0.01)<1e-12 && abs(full(q.JG) + 2)<1e-12);
	\end{verbatim}}
	Batch reports are invoked via \code{RUN\_NCP\_ALL('MaxProblems',10,'BuildPDF',true)} or \code{RUN\_NCP\_ALL('MaxDimension',10000,'BuildPDF',true,'Verbose',true)}, with the full batch writing
	333-row projected (\code{ncp\_results\_*}) and interior (\code{ncp\_results\_interior\_*}, replacing zero coordinates of $y_0$ with $\delta=10^{-6}$) files plus \code{ncp\_selection\_audit.csv} into \code{results\_ncp\_runs/}.
	
	\paragraph{\bfi{\texttt{Python} and \texttt{Julia} workflows}}
    
	Run \code{python3 test\_ncp\_portable.py} and \code{python3 gms\_ncp\_portable.py gms\_standalone\_mex/billups1\_example.gms}. Generate a 10-problem report with \code{python3 run\_ncp\_reports.py -{}-max-problems 10 -{}-pdf} or the full 597-entry audit (yielding 333 NCPs, 76 double-bounded, 183 free-variable, and 5 dimension-excluded entries) with \code{python3 run\_ncp\_reports.py -{}-pdf}. The \texttt{Julia} NCP wrapper
	(\code{GMSNCPPortable.jl}) and sanity test
	(\code{julia test\_ncp\_portable.jl}) included
	in the distribution were successfully exercised
	during final release verification.
	
Install \texttt{Python} dependencies via \code{python3 -m pip install -r requirements.txt}, run \code{python3 test\_portable.py}, and export \texttt{CSR} matrices via \code{python3 gms\_matrix\_py.py -{}-csr gms\_standalone\_mex/billups1\_example.gms /tmp/gms\_py\_csr.txt}. Direct \texttt{Python} usage opens with \code{MCP('gms\_standalone\_mex/billups1\_example.gms') as p:}, sets \code{x = p.x0.copy()}, and evaluates \code{p.F(x)} and \code{p.J\_sparse(x)}. Similarly, \texttt{Julia} provides \code{julia gms\_matrix\_jl.jl -{}-csr ... /tmp/gms\_jl\_csr.txt} and module \code{GMSPortable} (\code{MCP}, \code{residual}, \code{jacobian\_sparse}, and \code{close!}), with successful native matrix-export and NCP regression tests in the final release verification.

\subsection{Integration with an existing MCP solver}
\label{subsec:nlsolve-example}

To illustrate the practical utility of the portable evaluation
framework beyond function and Jacobian evaluations, we consider
its integration with the open-source \texttt{Julia} package
\texttt{NLsolve.jl} (v4.5.1), which provides the MCP solver
\code{mcpsolve}. The existing \texttt{Julia} interface supplies
the mapping $F$, its Jacobian $J$, the starting point $x_0$,
and the bounds $l$ and $u$ directly from a scalarized
\texttt{GAMS} file, without modifying the evaluation framework
or requiring a \texttt{GAMS} installation.

After building the shared library and installing
\texttt{NLsolve.jl}, the following example can be run
from the package root. For the small instances considered
here, the native sparse Jacobian is converted to a dense
matrix for use within the solver.

{\small\begin{verbatim}
import NLsolve
using LinearAlgebra
include("GMSPortable.jl")
using .GMSPortable

p = MCP("gms_standalone_mex/billups1_example.gms")
try
    x0 = copy(p.x0)
    n = length(x0)
    f!(F,x) = (F .= residual(p,x))
    j!(J,x) = (J .= Matrix(jacobian_sparse(p,x)))
    df = NLsolve.OnceDifferentiable(
        f!,j!,x0,similar(x0),zeros(n,n))
    r = NLsolve.mcpsolve(df,p.l,p.u,x0;
        method=:trust_region,reformulation=:smooth,
        ftol=1e-8,xtol=0.0,iterations=1000)
    x = r.zero
    F = residual(p,x)
    rho = all(isfinite,x) && all(isfinite,F) ?
        norm(x-clamp.(x-F,p.l,p.u),Inf) : Inf
    println("Dimension: ",n)
    println("Iterations: ",r.iterations)
    println("Converged: ",NLsolve.converged(r))
    println("MCP residual: ",rho)
finally
    close!(p)
end
\end{verbatim}}
The solver uses a Fischer--Burmeister-based reformulation
of the MCP, with mapping and derivative information supplied
by the shared \texttt{C++} evaluation core through the
\texttt{Julia} callbacks. Independently of the solver's
termination flag, solution quality is assessed using the
natural residual introduced in Section~\ref{sec:ncp},
$\|R_{\mathrm{MCP}}(x)\|_\infty$. A computed point with finite $x$ and $F(x)$ is accepted
as an approximate MCP solution if the residual is less than $ 10^{-8}$. The same procedure can be applied to supported scalarized
\texttt{MCPLIB} instances by replacing the input filename,
without constructing problem-specific mapping or Jacobian
callbacks. Table~\ref{tab:nlsolve-example} reports the
dimension, iteration count, solver convergence flag, and
final natural residual for selected instances, obtained using
the distributed script \code{run\_nlsolve\_examples.jl}.

For the \code{billups1} instance, the original
\texttt{GAMS} starting level $x_0=0$ is replaced by $x_0=1.5$
for this illustrative experiment, since the former
provides a poor starting point for the smooth
Fischer--Burmeister reformulation. The other instances
use their original \texttt{GAMS} starting levels.

\begin{table}[htbp]
    \centering
    \caption{Illustrative MCP solution results using
        \texttt{NLsolve.jl} and the portable
        \texttt{Julia} interface.}
    \label{tab:nlsolve-example}
    \small
    \setlength{\tabcolsep}{5pt}
    \begin{tabular}{lrrcr}
        \toprule
        Problem & $n$ & Iterations & Converged
        & $\|R_{\mathrm{MCP}}(x)\|_\infty$  \\
        \midrule
        \code{billups1} & 1 & 3 & yes
        & $1.608\times 10^{-9}$ \\
        \code{cycle1} & 1 & 6 & yes
        & $6.341\times 10^{-9}$ \\
        \code{munson42} & 2 & 14 & yes
        & $6.227\times 10^{-9}$ \\
        \bottomrule
    \end{tabular}
\end{table}

The purpose of this example is to demonstrate interoperability
with existing MCP solvers and direct reuse of the supported
benchmark instances, rather than to assess solver performance
or compare solution algorithms.
	
	\subsection{Benchmark database structure and \texttt{MEX} utilities}
	
	\texttt{TE.mat} stores a scalar struct \texttt{TE} whose nested struct \texttt{TE.problem} is keyed by 597 sorted problem names. Each entry, for example \texttt{q = S.TE.problem.(names\{1\})}, contains \texttt{q.x}, \texttt{q.gmsfile}, \texttt{q.dim}, \texttt{q.l}, and \texttt{q.u}. Reporting drivers resolve bundled inputs under \code{MCPLIB/}; any parsing or bound updates require rebuilding \code{TE.mat}.
	
	The \code{gms\_standalone\_mex/} folder contains the core and \texttt{MEX} sources (\code{gms\_mcp\_core.hpp}, \code{mex\_common.hpp}, \code{gms\_init\_mex.cpp}, \code{gms\_F\_mex.cpp}, \code{gms\_J\_mex.cpp}, \code{build\_gms\_mex.m}), regressions (\code{test\_billups.m}, \code{test\_partial\_matching.m}, \code{test\_v1\_regressions.m}, \code{core\_test.cpp}, \code{smoke\_v1.cpp}), and historical NCP database scripts (\code{classify\_mcp\_for\_ncp.m}, \code{mcp\_to\_ncp\_transform.m}, \code{gms\_ncp\_F.m}, \code{gms\_ncp\_J.m}, \code{build\_MCPLIB\_NCP\_TE.m}, \code{verify\_MCPLIB\_NCP\_TE.m}). In the separate \texttt{MEX} NCP database constructed by these utilities, entries corresponding to the affine transformation in Section~\ref{sec:ncp} set \code{q.source = 'GMS\_NCP'}, \code{q.type = 'NCP'}, and store \code{T.sign}, \code{T.shift}, and \code{T.kind} in \code{q.ncpTransform}, while both \texttt{MEX} and portable wrappers compute \code{x = c + s.*y}, \code{G = s.*F(x)}, and \code{JG = S*J\_F(x)*S} while preserving matrix dimension and sparsity.

\subsection{Automated release verification}

The distributed script \code{VERIFY\_ALL.py}
performs automated compilation, regression testing,
evaluation audits, host-interface diagnostics,
and independent comparisons.

After installing the required dependencies,
a complete release verification can be invoked
from the package root as follows:

{\small
	\begin{verbatim}
		python3 VERIFY_ALL.py \
		--final-release \
		--gams-dir "$GAMSDIR" \
		--gradcheck-dir "$HOME/gradCheck" \
		--parity-limit 10
	\end{verbatim}
}

Here, \code{GAMSDIR} identifies the external
\texttt{GAMS} installation or the directory
containing compatible runtime launchers, as
described in \code{README.md}.
The verifier produces a separate directory
containing execution logs and verification reports.
The strict final-release mode requires the external
dependencies needed for all defined stages.
	
\section{Conclusions, limitations, and future directions}\label{sec:conclusions}

We presented a portable \texttt{C++17} framework for constructing and evaluating MCPs from scalarized \texttt{GAMS} files, decoupling parsing, matching, and reverse-mode differentiation from \texttt{MATLAB} \texttt{MEX} and shared-library adapters (\texttt{MATLAB}/\texttt{Octave}, \texttt{Python}, and \texttt{Julia}). For one-sided MCPs, an exact affine transformation provides same-dimension NCP callbacks without requiring a separate transformed database. Across 598 examined files, 597 yielded supported MCP records and 333 admitted one-sided NCP reformulations, with portable \texttt{Python} diagnostics confirming finite evaluations for all 333 NCPs at interior points. Independent \texttt{GAMS} comparisons validated all 528 license-accessible mapping evaluations and 527 classical Jacobians without failure.

Several scope and validation boundaries constrain the present release:
\begin{itemize}
\item \emph{Scalarized input only:} General \texttt{GAMS} generation and indexed constructs are unsupported; model-affecting directives must be rejected before preprocessing.
\item \emph{Partial sense/bound diagnostics:} The parser catches primary incompatibilities but does not reproduce every \texttt{GAMS} \texttt{REDEF} diagnostic.
\item \emph{Approximate \texttt{eps} semantics:} Mapping \texttt{EPS} to \texttt{0.0} preserves numeric zero but discards \texttt{GAMS} sparse-record distinction~\cite{gams_parameters}.
\item \emph{Nonsmooth derivatives:} Reverse accumulation follows graph conventions and need not return a classical or Clarke generalized Jacobian even when cancellation yields a smooth composed function.
\item \emph{Numerical-domain propagation:} Floating-point \texttt{NaN}/\texttt{Inf} propagate without automatic exception conversion; bound feasibility does not ensure \mbox{membership in $\mathcal{D}$.}
\item \emph{Per-call \texttt{MEX} reconstruction:} Rebuilding \texttt{CompiledExpr} graphs on every \texttt{MEX} callback incurs overhead that requires profiling against the persistent shared-library representation.
\item \emph{Internal serialization format:}
Although \texttt{P.code} validates integer
fields, index bounds, and graph topology,
$P$ is an internal representation rather than
a hardened public interchange format.
\item \emph{Incomplete multilanguage parity:}
Although the \texttt{MATLAB}, \texttt{GNU Octave},
\texttt{Python}, and \texttt{Julia} workflows
were successfully exercised, benchmark-wide
cross-language parity remains unverified.
\item \emph{Incomplete semantic coverage:}
Despite the targeted scalar-semantics regressions,
exhaustive coverage of all supported expression
combinations, boundary cases, and source-language
semantics remains open.
\item \emph{Independent reference coverage:}
The installed \texttt{GAMS} demo license excluded
69 MCP instances from independent reference
generation. Agreement at the exported reference
points does not establish fidelity at arbitrary
untested points.

\item \emph{Diagnostic acceptance criteria:}
The finite-difference and directional derivative
diagnostics report numerical discrepancies without
imposing explicit numerical acceptance thresholds.
Successful execution must therefore be distinguished
from tolerance-based derivative validation.
\end{itemize}

Future work includes expanding independent
semantic and benchmark-wide cross-language parity
tests, further hardening the internal serialization
format, extending independent reference coverage,
standardizing nonfinite handling across callbacks
and reports, and profiling evaluation runtime.

\section*{Declarations}

\noindent {\small
{\bf Conflicts of Interest.}
The authors declare that they have no conflict of interest of any kind related to the manuscript.}

\noindent {\small
		{\bf Data Availability Statement.}
		The source code, scalarized benchmark inputs,
		benchmark metadata, evaluation and validation
		scripts, recorded numerical results, and
		reproducibility instructions are provided in
		the supplementary software package
		\texttt{gms\_portable}~v1 accompanying this article.
		The package is also available at
		\url{https://github.com/mortezakimiaei/gms_portable}.
		The package includes an automated verification
		script and SHA-256 checksums for the distributed
		files. External software and licenses are not
		redistributed.}

\noindent {\small
{\bf Declaration Related to Generative AI and AI-Assisted Technologies.}
In the course of preparing this work, the authors used \texttt{ChatGPT 5.6} to structure the presentation and improve the language in some parts. Subsequently, the authors carefully reviewed and edited the manuscript as required, assuming full responsibility for the content reported hereby.}

\noindent {\small
{\bf Funding.} The first author acknowledges support from the Austrian Science Fund (FWF) under \url{https://doi.org/10.55776/PAT2747625}. The third author is supported by CNPq Grant 307509/2023-0. The fourth author is supported in part by CNPq Grant 306775/2023-9 and by FAPERJ Grant E-26/200.165/2026.}
  \appendix
  
 \section{Worked examples and NCP sanity tests}
 \label{app:examples}
 
 The hand-derived examples below specify expected behavior under scalarization.
 
 \paragraph{A minimal scalar MCP}
 Declaring \code{Variables x1; Equations e1; e1.. sqr(x1 - 1) =G= 1.01; x1.l = 0; x1.lo = 0; Model m / e1.x1 /; Solve m using MCP;} (\code{billups1\_example.gms}) yields $0\le x_1<+\infty$ and $F_1(x_1)=(x_1-1)^2-1.01$, so $F_1(0)=-0.01$ and $F_1'(0)=-2$ (with feasible solution $x_1^*=1+\sqrt{1.01}$).
 
 \paragraph{An unmatched fixed full variable}
 Declaring \code{Variables x1, x2, zfix; Equations e1, e2; e1.. x1 + x2 + zfix =E= 5; e2.. x2*x2 =G= 1; x1.l = 0; x2.l = 2; zfix.fx = 3; Model m / e1.x1, e2.x2 /; Solve m using MCP;} reduces $z=(x_1,x_2,z_{\mathrm{fix}})$ to $x=(x_1,x_2)\in\R^2$ with $z_{\mathrm{fix}}=3$, giving
 \[
 F(x)=\begin{bmatrix}x_1+x_2-2\\x_2^2-1\end{bmatrix},\qquad
 F(0,2)=\begin{bmatrix}0\\3\end{bmatrix},\qquad
 J(0,2)=\begin{bmatrix}1&1\\0&4\end{bmatrix}.
 \]
 Because both MCP variables are free, \code{=G=} still enforces $F_2(x)=0$ \cite{gams_modelsolve}. Replacing \code{zfix.fx = 3} with \code{zfix.lo = 3; zfix.up = 3; zfix.l = 0;} must still substitute $3$ rather than the stale level $0$.
 
 \paragraph{Automatic matching of free variables}
 With \code{Variables x1, x2, x3, zfix; Equations e1, e2, e3; e1.. x1 + x2 + zfix =E= 5; e2.. x2 =E= 2; e3.. x3 - zfix =E= 1; zfix.fx = 3; Model m / e1.x1, e2, e3 /; Solve m using MCP;}, bare equality rows \code{e2, e3} auto-pair deterministically with free variables $x_2, x_3$ (\code{matchingMode = 'explicit-plus-free-auto'}), yielding
 \[
 F(x)=\begin{bmatrix}x_1+x_2-2\\x_2-2\\x_3-4\end{bmatrix},\qquad
 J(x)=\begin{bmatrix}1&1&0\\0&1&0\\0&0&1\end{bmatrix},
 \mbox{with solution $(0,2,4)^\mathsf{T}$.}
 \]

  \paragraph{NCP integration sanity tests}
 \label{app:ncp-smoke}
 
 Table~\ref{tab:ncp-smoke-tests} lists three cases covering native NCPs, lower shifts, and start projection, plus the mixed lower/upper reflection fixture (\code{Variables x1, x2; Equations e1, e2; e1.. 2*(x1-2) + 3*(x2-5) + 1 =G= 0; e2.. -5*(x1-2) + 7*(x2-5) - 2 =L= 0; x1.lo = 2; x1.l = 3; x2.up = 5; x2.l = 3; Model m / e1.x1, e2.x2 /; Solve m using MCP;}), where $x_0=(3,3)^\mathsf{T}$, $y_0=(1,2)^\mathsf{T}$, $F(x_0)=(-3,-21)^\mathsf{T}$, $G(y_0)=(-3,21)^\mathsf{T}$, and $J_G(y_0)=\bigl[\begin{smallmatrix}2&-3\\5&7\end{smallmatrix}\bigr]$.
 
\begin{table}[htbp]
	\centering
	\caption{Representative cases and an additional reflection reference for NCP integration checks.}
	\label{tab:ncp-smoke-tests}
	\small
	\setlength{\tabcolsep}{5pt}
	\begin{tabularx}{\linewidth}{
			>{\raggedright\arraybackslash}p{0.35\linewidth}
			>{\raggedright\arraybackslash}p{0.25\linewidth}
			>{\raggedright\arraybackslash}X}
		\toprule
		Problem or reference & Transformation & Purpose \\
		\midrule
		\code{billups1\_defx0} & \code{NCP\_NATIVE} & Native NCP callback path \\
		\code{shubik29\_defx0} & \code{NCP\_LOWER\_SHIFT} & Nonzero lower-bound translation \\
		\code{hanskoop5\_defx0} & \code{NCP\_LOWER\_SHIFT} & Translation and projected start \\
		Mixed lower/upper example & Shift and reflection & Both row and column sign factors \\
		\bottomrule
	\end{tabularx}
\end{table}
 \section{\texttt{MEX} build procedure, parser algorithm and regression matrix}
 \label{app:build}
 
 From \code{gms\_standalone\_mex/}, clear existing functions (\code{clear gms\_init\_mex gms\_F\_mex gms\_J\_mex}), execute \code{build\_gms\_mex} (which passes \code{-R2017b} and \code{-std=c++17 -O2}), repeat the \code{clear} command, call \code{rehash}, and verify paths with \code{which gms\_init\_mex -all} (producing \code{*.mexa64} on 64-bit \texttt{Linux}).

\paragraph{\texttt{MEX} build procedure and parser algorithm}
 
 The \texttt{MATLAB}/\texttt{MEX} pipeline executes 18 steps:
 \begin{enumerate}
 	\item Invoke \code{[x0,l,u,P] = gms\_init\_mex(filename)}.
 	\item Read text within the $512$~MiB file-size guard.
 	\item Classify comments and directives before stripping text: preserve indented multiplication stars, strip whole-line \code{*} and \code{\$ontext...\$offtext} comments, ignore allowlisted presentation directives, and reject model-affecting directives.
 	\item Split statements at unquoted semicolons.
 	\item Parse scalar variable declarations and apply \texttt{GAMS} default bounds (retaining continuous bounds for discrete types).
 	\item Parse scalar equations, compile $\operatorname{LHS}-\operatorname{RHS}$ under \texttt{GAMS} precedence/associativity, and store the relation marker separately.
 	\item Apply \code{.l}, \code{.lo}, \code{.up}, and \code{.fx} assignments in source order prior to the solve, normalizing fixed substitution values from equal finite bounds and rejecting post-solve edits.
 	\item Enforce a unique case-insensitive \code{Solve ... using MCP} and matching \code{Model} statement (honoring declaration order for \code{all}).
 	\item Install explicit \code{equation.variable} pairs and reject duplicates.
 	\item Reject incompatible explicit sense/bound pairs (\code{=G=} with upper-only, \code{=L=} with lower-only).
 	\item Remove explicitly matched fixed columns and paired rows while retaining their bound values.
 	\item Recompute variables used in surviving selected equations.
 	\item Retain unmatched used fixed variables as constants and reject unmatched bounded nonfixed variables.
 	\item Verify equal counts of remaining unmatched \code{=E=} rows and unmatched free columns, pairing them deterministically.
 	\item Order MCP variables by declaration order, align paired rows, verify squareness, and record mappings/mode.
 	\item Serialize MCP vectors, fixed full-space data, mappings, and \code{P.code} node arrays into \texttt{MATLAB} structure $P$.
 	\item In \code{gms\_F\_mex(P,x)}, restore the full vector with fixed values, rebuild/validate graphs from \code{P.code}, and evaluate $F(x)$.
 	\item In \code{gms\_J\_mex(P,x)}, rebuild graphs, run reverse accumulation, restrict columns to MCP variables, and assemble a sparse \texttt{CSC} matrix.
 \end{enumerate}
 \paragraph{Recommended regression matrix}
 \label{app:regression}
 
 Table~\ref{tab:regression-matrix} outlines conformance targets for parsing, matching, derivatives, and robustness; execution status is tracked separately.
 
\begin{longtable}{
		>{\raggedright\arraybackslash}p{0.33\linewidth}
		>{\raggedright\arraybackslash}p{0.33\linewidth}
		>{\raggedright\arraybackslash}p{0.34\linewidth}}
	\caption{Regression targets for parsing, source semantics, matching, derivatives, and robustness; execution status is reported separately.}\label{tab:regression-matrix}\\
	\toprule
	Case & Expected result & Purpose \\
	\midrule
	\endfirsthead
	\toprule
	Case & Expected result & Purpose \\
	\midrule
	\endhead
	\bottomrule
	\endfoot
	Simple explicit pair &
	$F(0) = -0.01$, $J(0) = -2$
	for the Billups example &
	Verify values against analytic reference. \\
	\addlinespace[2pt]
	Indented multiplication star & Preserve expression and values & Prevent comment stripping from deleting algebra. \\
	\addlinespace[2pt]
	Indexed \texttt{GAMS} & Reject explicitly & Enforce scalarized input boundary. \\
	\addlinespace[2pt]
	Unsupported conditional/include directives & Reject before directive removal & Prevent altered instance construction. \\
	\addlinespace[2pt]
	Unmatched fixed used variable & Omit from MCP vector; restore bound value & Verify MCP/full-variable separation. \\
	\addlinespace[2pt]
	Equal fixed bounds with stale \code{.l} & Restore common bound rather than level & Detect incorrect fixed substitution. \\
	\addlinespace[2pt]
	Unmatched bounded nonfixed variable & Reject & Enforce matching rules. \\
	\addlinespace[2pt]
	Unmatched free variables and equality rows & Pair deterministically after count check & Verify ordering and free/equality completion. \\
	\addlinespace[2pt]
	Explicitly matched fixed variable & Remove fixed column and paired row & Verify fixed-pair reduction. \\
	\addlinespace[2pt]
	Upper-only variable with \code{=G=} & Reject & Check sense/bound compatibility. \\
	\addlinespace[2pt]
	Lower-only variable with \code{=L=} & Reject & Check sense/bound compatibility. \\
	\addlinespace[2pt]
	Missing, multiple, or duplicate \code{Model}/\code{Solve} & Reject & Prevent ambiguous model selection. \\
	\addlinespace[2pt]
	Case variation in \code{Model}/\code{Solve} & Select the same model & Verify case-insensitive naming. \\
	\addlinespace[2pt]
	Source-order assignments & Use instance state at solve position & Detect retroactive assignment changes. \\
	\addlinespace[2pt]
	Integer declaration & Use default bounds $[0, +\infty)$ & Preserve bounds under continuous relaxation. \\
	\addlinespace[2pt]
	Precedence and associativity & \code{2**2**3 = 64}, \code{-2**2 = -4} & Verify \texttt{GAMS} operator rules. \\
	\addlinespace[2pt]
	Wrong arity or trailing tokens & Reject & Prevent partial expression parsing. \\
	\addlinespace[2pt]
	\code{errorf} at zero & Value $1/2$, derivative $1/\sqrt{2\pi}$ & Distinguish normal CDF from \code{erf}. \\
	\addlinespace[2pt]
	Power zero-base cases & \code{cvpower(0,0) = 0}, \code{vcpower(0,0) = 1} & Verify function-specific semantics. \\
	\addlinespace[2pt]
	Variable power with nonpositive base & Check domain and reverse rule separately & Avoid conflating generic \code{POW} with source rules. \\
	\addlinespace[2pt]
	Nonsmooth \code{abs}, \code{min}, \code{max} & Return documented graph convention & Ensure reproducibility at ties/kinks. \\
	\addlinespace[2pt]
	Smooth map with nonsmooth primitives & Return graph value $3/4$ vs.\ analytic $1$ & Document derivative convention boundary. \\
	\addlinespace[2pt]
	\code{NaN}/\code{Inf} outputs & Preserve or classify nonfinite values & Test callback and reporting handling. \\
	\addlinespace[2pt]
	Large scalar expression & Respect size/depth limits cleanly & Test parser robustness. \\
	\addlinespace[2pt]
	Mutated \code{P.code} indices & Reject noninteger/out-of-range fields & Test stricter deserialization checks. \\
	\addlinespace[2pt]
	Point-dependent numerical zeros & Do not assume fixed sparsity pattern & Verify numerical sparse storage. \\
	\addlinespace[2pt]
	Mixed lower/upper NCP & Match analytic reference in Section~\ref{sec:ncp} & Exercise both derivative sign factors. \\
\end{longtable}
 \section{Derivative validation protocols and formulas}
 \label{app:derivative-validation}
 
Derivative accuracy is assessed through
 	two complementary checks: (1) comparing $F$ and $J$ against \texttt{GAMS}/\texttt{CONVERT} exports (\code{./RUN\_GAMS\_ALL\_MCP.sh .} and \code{compare\_gams\_references.py}), and (2) comparing $J$ against finite differences of $F$ on smooth problems (summarized in Section~\ref{sec:validation} and Table~\ref{tab:gams-independent-validation}).
 
 \paragraph{Independent \texttt{GAMS} scaling formulas}
 For each reference generated via \texttt{CONVERT} (\code{DumpGDX}/\code{DictMap}), rows and columns are aligned by \texttt{GAMS} names and evaluated at the \texttt{GAMS}-exported point (which differed from the stored default start in 66 cases). Using \texttt{GAMS} equation level $L_i^G$ and RHS $b_i$ ($F_i^G=L_i^G-b_i$), we define the raw diagnostic $e_{F,\mathrm{raw}}=\|F^P-F^G\|_\infty/\max\{1,\|F^P\|_\infty,\|F^G\|_\infty\}$ and the cancellation-safe row-scaled discrepancy
 \[
 e_F=\max_i\frac{|F_i^P-F_i^G|}{s_i},\qquad
 s_i=\max\left\{1,\,|b_i|,\,|L_i^G|,\,\sum_j|J_{ij}^G|\max\{1,|x_j|\}\right\},
 \]
 alongside the elementwise Jacobian error $e_J=\max_{i,j}|J_{ij}^P-J_{ij}^G|/\max\{1,|J_{ij}^P|,|J_{ij}^G|\}$, with acceptance thresholds $e_F,e_J\le 10^{-10}$.
 
 \paragraph{Finite-difference step definitions}
 At finite bound-feasible points ($l\le x\le u$), each coordinate $j$ is perturbed within bounds using $h=\rho\max\{1,|x_j|\}$ ($\rho=\mathtt{eps}^{1/3}$) to form increments $h_+=x_j^+-x_j$ and $h_-=x_j-x_j^-$, yielding the weighted two-sided or one-sided finite-difference column $J_j^{\mathrm{fd}}$ across scales $\rho/10, \rho, 10\rho$. Across six representative problems at scale $\rho$,
 252 columns used two-sided checks
 (maximum scaled error $6.79\times10^{-9}$)
 and 31 used one-sided checks
 (maximum scaled error $6.06\times10^{-6}$),
 with no unresolved evaluations.
 Across the three step scales, 849 column
 evaluations were resolved in each of the
 \texttt{Python} and \texttt{MATLAB}/\texttt{MEX}
 diagnostics. No explicit numerical acceptance
 threshold was imposed.

\paragraph{Additional directional derivative diagnostics}
 The external \texttt{gradCheck} tool was exercised
 through \code{RUN\_GRADCHECK\_VALIDATION.m} and
 \code{gms\_gradcheck\_callback.m}.
 The 25 directional trials yielded a maximum
 minimum error of $6.57\times10^{-8}$ and a maximum
 final error of $2.46$. These quantities are reported
 as diagnostics rather than tolerance-based acceptance
 results, since no numerical acceptance threshold
 was imposed.

Reference regeneration should be performed
	in a separate copy or through the isolated
	workflow provided by \code{VERIFY\_ALL.py},
	to preserve the distributed archived evidence.
 \end{sloppypar}

 \bibliography{gms}
 
\end{document}